\documentclass{amsart}
\usepackage[utf8]{inputenc}

\usepackage{amsmath,amsfonts, amssymb}
\usepackage{mathtools}
\usepackage{graphicx}
\usepackage[x11names]{xcolor}
\usepackage{enumerate}
\usepackage{cite}
\usepackage{booktabs}
\usepackage[normalem]{ulem}

\usepackage{stmaryrd} 

\usepackage{quiver}
\usepackage{tikz}

\usepackage{fullpage}
\usepackage[active]{srcltx}

\usepackage{changepage}

\usepackage{chngcntr}

\usepackage{multibib}

\usepackage{url}
\usepackage{hyperref}
\hypersetup{
	colorlinks,
	linkcolor={red!50!black},
	citecolor={blue!50!black},
	urlcolor={blue!80!black}
}  

\theoremstyle{plain}
\newtheorem{theorem}{Theorem}[section]
\newtheorem*{thm:chfunction}{Theorem~\ref{thm:chfunction}}
\newtheorem*{thm:chfunctionext}{Theorem~\ref{thm:chfunctionext}}
\newtheorem*{thm:bothbounds}{Theorem~\ref{thm:bothbounds}}
\newtheorem*{thm:bothboundslinks}{Theorem~\ref{thm:bothboundslinks}}

\newtheorem{cor}[theorem]{Corollary}
\newtheorem{conj}[theorem]{Conjecture}
\newtheorem{prop}[theorem]{Proposition}
\newtheorem{lemma}[theorem]{Lemma}
\newtheorem{claim}[theorem]{Claim}

\newtheorem*{thm:main}{Theorem~\ref{thm:main}}
\newtheorem*{conj:gmn=g}{Conjecture~\ref{conj:gmn=g}}

\theoremstyle{definition}

\newtheorem{remark}[theorem]{Remark}

\newcommand{\comment}[1]{}

\newcommand{\nbhd}{\ensuremath{\mathcal{N}}}

\newcommand{\Q}{\ensuremath{\mathbb{Q}}}

\newcommand{\Z}{\ensuremath{\mathbb{Z}}}

\newcommand{\RP}{\ensuremath{\mathbb{RP}}}

\newcommand{\cut}{\ensuremath{\backslash}}

\newcommand{\interbit}[1]{\intertext{\hspace*{5em} {\em #1}}}

\usepackage{calc}

\definecolor{amaranth}{rgb}{0.9, 0.17, 0.31} 
\definecolor{carrotorange}{rgb}{0.93, 0.57, 0.13} 
\definecolor{citrine}{rgb}{0.89, 0.82, 0.04} 
\definecolor{dartmouthgreen}{rgb}{0.05, 0.5, 0.06} 
\definecolor{ballblue}{rgb}{0.13, 0.67, 0.8} 
\definecolor{ceruleanblue}{rgb}{0.16, 0.32, 0.75} 
\definecolor{amethyst}{rgb}{0.6, 0.4, 0.8} 
\definecolor{amber}{rgb}{1.0, 0.75, 0.0} 
\definecolor{burlywood}{rgb}{0.87, 0.72, 0.53} 
\definecolor{beaublue}{rgb}{0.74, 0.83, 0.9} 

\newcommand{\ulneg}[1]{{\color{amaranth}\uline{\color{black}#1}}}
\newcommand{\ulpos}[1]{{\color{dartmouthgreen}\uline{\color{black}#1}}}
\newcommand{\ulunk}[1]{{\color{ballblue}\uline{\color{black}#1}}}

\title{Tunnel number one knots in lens spaces with planar rational Seifert surfaces are simple}
\author{Kenneth Baker}
\address{Department of Mathematics, University of Miami, Coral Gables, FL 33146, USA}
\email{k.baker1@miami.edu}


\begin{document}

\begin{abstract}
    We show that any non-trivial tunnel number one knot in a lens space with a surgery to a non-prime manifold with an $S^1\times S^2$ summand is a simple knot. Our proof further shows that if such a knot also admits a non-trivial surgery to a lens space, then the knot belongs to a certain family of cabled  torus knots and the surgery is an orientation-reversing cosmetic surgery.  The proof relies upon the results of Greene-Liang-Luecke about simple knots with planar Seifert surfaces and Li-Moriah-Pinsky about doubly primitive presentations of tunnel number one knots. 
\end{abstract}

\maketitle

\section{Introduction}
A {\em doubly primitive} presentation of a knot in a 3-manifold is an embedding of the knot in a genus $2$ Heegaard surface so that each handlebody on either side has a meridional disk that the knot intersects transversally just once.  Berge observed that a doubly primitive presentation of a knot confers an integral Dehn surgery to a lens space along the slope of its framing by the Heegaard surface and proposed a classification of doubly primitive presentations of knots in $S^3$ \cite{berge}.  Gordon elevated this to the Berge Conjecture, that an integral Dehn surgery on a knot in $S^3$ to a lens space only occurs when the knot has such a doubly primitive presentation \cite[Problem 1.78]{gordon}.\footnote{Among knots in $S^3$, only torus knots admit non-integral Dehn surgeries to lens spaces \cite{CGLS}, and these are well understood \cite{moser}.}

One may readily show that the surgery dual knot to a doubly primitive presentation admits a $(1,1)$-presentation, that is a $1$-bridge presentation with respect to the genus $1$ Heegaard splitting of the lens space.  Berge further shows that for doubly primitive presentations of knots in $S^3$, this surgery dual knot in fact admits a special $1$-bridge presentation that has come to be called {\em simple}.\footnote{Such knots have also been called {\em grid number one} \cite{BakerGrigsbyHedden,BakerGrigsby}.} Given a minimally intersecting pair of meridional disks of the solid tori on either side of the Heegaard torus of a lens space, a simple knot is the union of an arc in each. When oriented, there is exactly one simple knot per non-trivial homology class.  We may regard the trivial knot as the simple knot in the trivial homology class.  The Berge Conjecture is often recast as proposing that only simple knots in lens spaces admit integral surgeries to $S^3$.
Building on this perspective, Greene confirmed that Berge's listing of doubly primitive knots is complete by determining the simple knots in lens spaces that admit an integral $S^3$ surgery  \cite{greene-lensspacerealization}.

The Berge Conjecture has an analogous conjecture for integral Dehn surgeries between $S^1 \times S^2$ and lens spaces, cf.\ \cite[Conjecture 1.9]{greene-lensspacerealization} and \cite[Conjecture 1.1]{BakerBuckLecuona}. Baker-Buck-Lecuona give a proposed classification of doubly primitive presentations of knots in $S^1 \times S^2$ and the homology classes of the corresponding simple knots \cite{BakerBuckLecuona}.  Greene-Liang-Luecke recently finished confirmation that this listing is complete by determining the simple knots in lens spaces that admit an integral $S^1 \times S^2$ surgery \cite{GLL}.  

To do so, in \cite{GLL} Greene-Liang-Luecke determined constraints on homology classes of simple knots in lens spaces containing all simple knots that have a rational planar Seifert surface
and found that the homology classes of the fibered ones agreed with the listing in \cite{BakerBuckLecuona}. As any knot in a lens space with a surgery to $S^1 \times S^2$ must have fibered exterior with a planar rational Seifert surface as a fiber \cite{nivafaee}, this completed the confirmation.
Many simple knots with a rational planar Seifert surface, however, are not fibered.  Hence they admit a surgery to a non-prime manifold with an $S^1 \times S^2$ summand.  Greene-Liang-Luecke classify these non-fibered simple knots with rational planar Seifert surfaces as follows:




\begin{theorem}[Theorem 1.2 \cite{GLL}]\label{thm:GLLmainreducible}
     Let $K \subset L(p, m)$ be a simple knot with a
planar Seifert surface with $q > 1$ boundary components and longitudinal slope $\lambda$, and suppose
that $K(\lambda)$ is not prime. Then there are integers $k > 1$ and $0 < d < q$, with $\gcd(q,d)=1$, such that up to
diffeomorphism of $L(p, m)$, possibly orientation-reversing, $p = kq^2$, $m = kdq + 1$, and $K(\lambda) =(S^1 \times S^2)\#L(k, 1)$. Moreover, either
\begin{enumerate}
    \item $\pm[K] = kdq\mu \in H_1(L(p, m))$; or
    \item $\pm[K] = kq\mu \in H_1(L(p, m))$, and $K$ is a $k$-fold cable on the $(q, q)$-torus knot in $L(p, m)$.
\end{enumerate}
\end{theorem}

\begin{figure}
    \centering
    \includegraphics[width=0.8\linewidth]{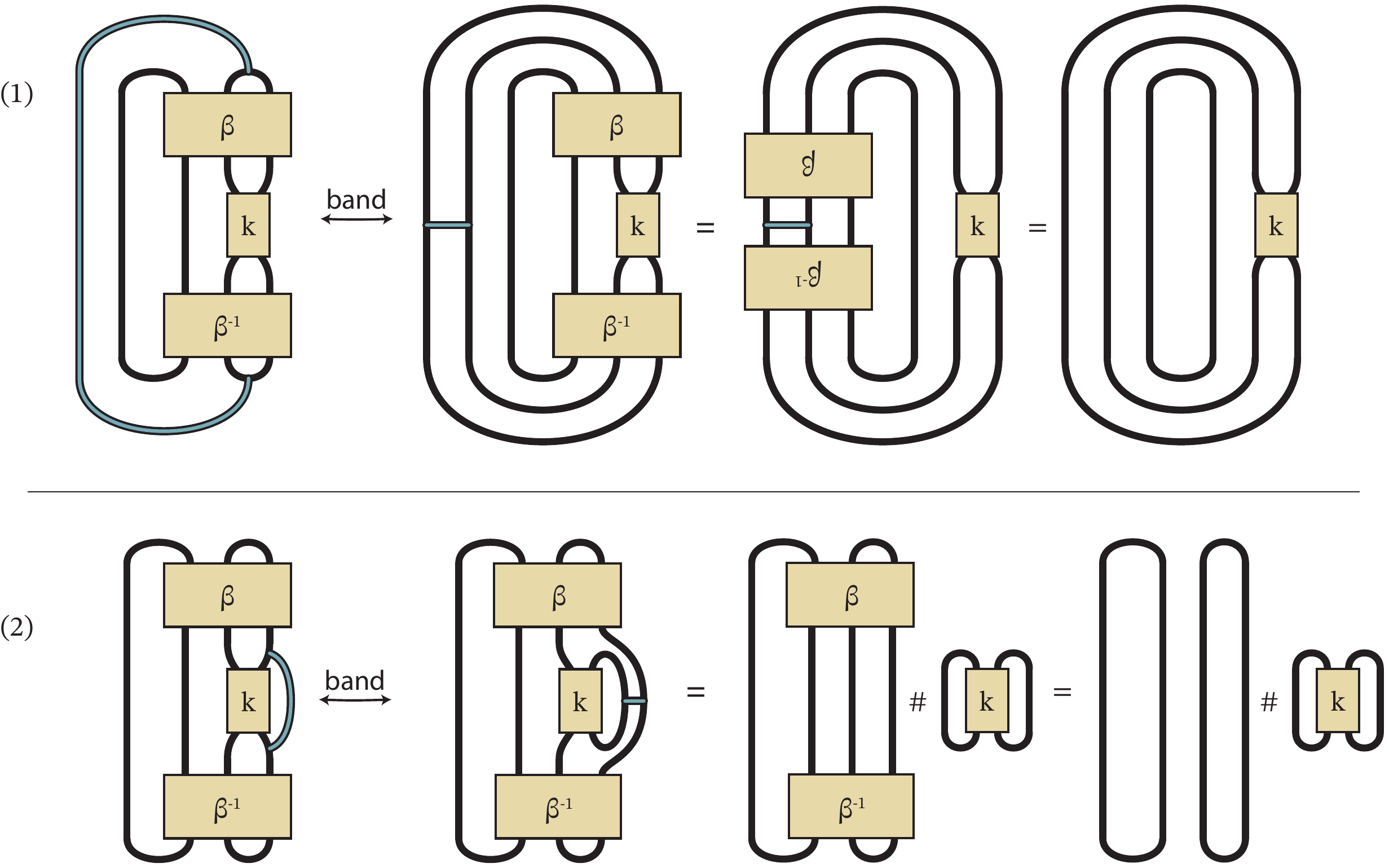}
    \caption{Two bandings from the plat closure of $\beta \sigma_2^k \beta^{-1}$ to the 
    connected sum of the unlink and the $(2,k)$-torus link.}
    \label{fig:2bridgebandingtypes}
\end{figure}

As discussed in the proofs of \cite[Theorem 13.1]{GLL} and further below in Section~\ref{sec:background}, we can visualize these simple knots and their reducible surgeries through the Montesinos trick as bandings from the two-bridge link $B(p/m)=B(\frac{kq^2}{kdq+1})$ to $B(0/1)\# B(k/1)$, the connected sum of the unlink and the $(2,k)$-torus link, along two types of arcs.  These two types of arcs and their bandings are shown in Figure~\ref{fig:2bridgebandingtypes}.
Observe that the two-bridge link $B(\frac{kq^2}{kdq+1})$ may be viewed as a plat closure of a 3-braid  $\beta \sigma_2^k \beta^{-1}$ so that the banding of type (1) produces its braid closure.

This perspective gets us a bit more clarity on the knots of type (1). We may view them as a generalization of the surgery duals to Berge knots that embed in a trefoil or figure-eight knot fiber.  Following the proofs of \cite[Theorem 13.1]{GLL} and \cite[Theorem 2]{Baker-Cabling} and the paragraph after the proof of \cite[Proposition 2.2]{BakerBuckLecuona} we obtain:
\begin{lemma}\label{lem:redGOFKknots}
    The simple knots of type (1) in Theorem~\ref{thm:GLLmainreducible} are, up to diffeomorphism, surgery dual to knots that embed in a once-punctured torus fiber of a genus one fibered knot in $S^1 \times S^2 \# L(k,1)$. \qed
\end{lemma}

\begin{figure}
    \centering
    \includegraphics[width=0.8\linewidth]{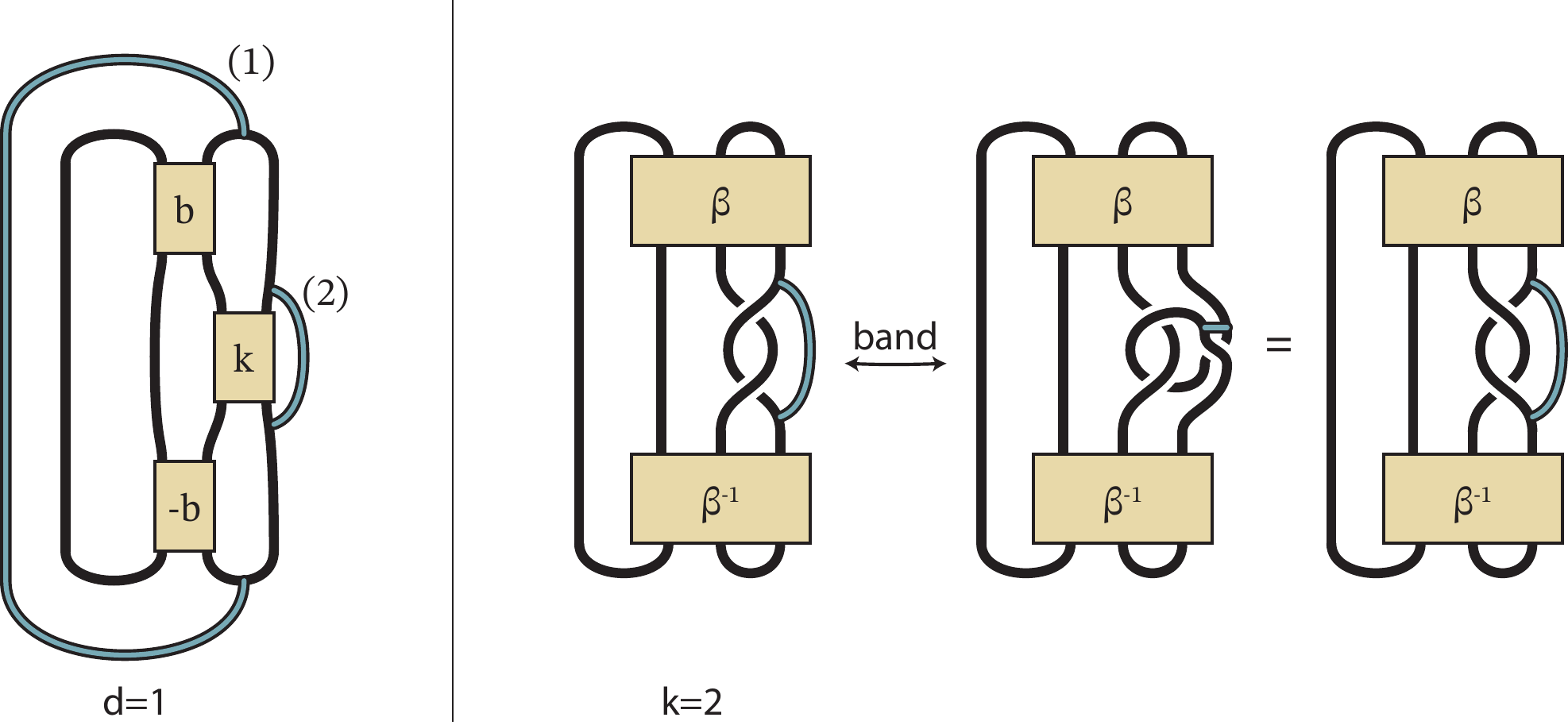}
    \caption{(Left) When $d=1$, the two arc types (1) and (2) are isotopic.  (Right) 
    When $k=2$ a banding with a half-twist along the type (2) arc is a reflective cosmetic banding.  A mirror of the link on the far right across a horizontal line gives back the original link.}
    \label{fig:dis1andkis2}
\end{figure}

\begin{remark}\label{rem:observationsaboutd=1andaboutk=2}
    Let us further make two observations about the simple knots of Theorem~\ref{thm:GLLmainreducible}.  
    \begin{enumerate}
        \item 
        If $d=1$ or $d=q-1$, then simple knots of types (1) and (2) coincide.  Indeed, in that case $L(p,m)\cong L(kq^2,kq+1)$ which is the double branched cover of the corresponding two-bridge link $B(\frac{kq^2}{kq+1})$ arising as a plat closure of $\sigma_1^q \sigma_2^k \sigma_1^{-q}$ where the two arc types depicted in Figure~\ref{fig:2bridgebandingtypes} are now seen in Figure~\ref{fig:dis1andkis2}(Left) to be related by an isotopy preserving their framings.
        \item 
        If $k=2$ then the simple knots of type (2) also admit a reflective cosmetic surgery, a surgery to $-L(p,m)$, along an adjacent integral slope.  This is depicted as half-twisted banding from $B(\frac{2q^2}{2q+1})$ to $-B(\frac{2q^2}{2q+1})$ in Figure~\ref{fig:dis1andkis2}(Right).
    \end{enumerate}
\end{remark}

\cite[Theorem 1.9]{GLL} shows that any knot in a lens space with irreducible exterior and a surgery to $(S^1 \times S^2) \# N$ for some non-trivial rational homology sphere $N$ `looks like' the simple knot in its same homology class.  This provides another generalization of the Berge Conjecture.
\begin{conj}
    If a knot in a lens space with irreducible exterior admits a surgery to $(S^1 \times S^2) \# N$ for some rational homology sphere $N\not\cong S^3$, then the knot is simple.
\end{conj}

Our main theorem states that the conjecture is true if such a knot has {\em tunnel number one}, that is, if its exterior has a genus $2$ Heegaard splitting.  Our proof further shows that if the knot also has a non-trivial lens space surgery then it is as in Remark~\ref{rem:observationsaboutd=1andaboutk=2}(2).

\begin{thm:main}
    Let $K$ be a non-trivial tunnel number one knot in a lens space $Y$.  Suppose $K$ admits a surgery to $(S^1 \times S^2) \# N$ where $N \not \cong S^3$.  Then $K$ is a simple knot classified in Theorem~\ref{thm:GLLmainreducible}.

    Moreover, if $K$ also has another non-trivial surgery to a lens space, then $K$ is a simple knot of type (2) classified in Theorem~\ref{thm:GLLmainreducible} with  $k=2$.  In particular, up to diffeomorphism, $K$ is the simple knot in the $\pm2q$th homology class in  $Y=L(2q^2, 2dq+1)$ and has both an orientation-reversing cosmetic surgery and a surgery to $(S^1\times S^2)\#L(2,1)$.  
\end{thm:main}

Section~\ref{sec:proofofmain} proves the theorem using Proposition~\ref{prop:equivalentplats} from Section~\ref{sec:equivalenceofplats}.  Section~\ref{sec:background} establishes some foundations.

\subsection{Doubly primitive presentations and lens space surgeries}

Any knot with a doubly primitive presentation has tunnel number one, however there are plenty of knots with tunnel number one that do not admit a doubly primitive presentation. Nevertheless, Li-Moriah-Pinsky showed that knots in $S^3$ with tunnel number one satisfy the Berge Conjecture \cite{LiMoriahPinsky}.  More broadly, they show the following.

\begin{theorem}[{\cite[Theorem 7]{LiMoriahPinsky}}]\label{thm:LMP}
    Let $K$ be a knot in $S^3$, $S^1 \times S^2$, or $(S^1 \times S^2) \# L(p,q)$ with tunnel number one and irreducible exterior.  If a non-trivial Dehn surgery on $K$ yields a lens space, then $K$ admits a doubly primitive presentation. 
\end{theorem}
The proof of \cite[Lemma 1.1.3]{LiMoriahPinsky} shows that if the Dehn surgery is non-integral, then $K$ is a torus knot in either $S^3$ or $S^1 \times S^2$.  When the Dehn surgery is integral, it is acknowledged \cite[\P1 p.\ 3273]{LiMoriahPinsky} that this integral slope might not agree with the framing by the determined doubly primitive presentation. 

If the surgery framing agrees with the framing of the doubly primitive presentation, the dual knot in the lens space must be simple since each of $S^3$, $S^1 \times S^2$, and $(S^1 \times S^2) \# L(p,q)$ are {\em wave-coherent} by \cite{NegamiOkita}, see \cite[\S4]{BakerBuckLecuona}.  (Alternatively: the dual knot is necessarily a $(1,1)$-knot. For $S^3$, Berge shows the dual knot is simple \cite{berge}.  For $S^1 \times S^2$ and $(S^1 \times S^2) \# L(p,q)$, Greene-Liang-Luecke show the dual knot is also $HF$-simple because its exterior is a generalized solid torus \cite[Theorem 1.9]{GLL}.  Then  \cite[Proposition 3.3]{HeddenOnFloerHomologyandtheBergeConj} implies the dual knot is simple.)

If the surgery framing does not agree with the framing of the doubly primitive presentation, then these framings must be distance 1 since they both give lens space surgeries \cite{CGLS}.
When the manifold is $S^3$ or $S^1 \times S^2$, \cite[Theorem 10]{BakerDoleshalHoffman} shows that these framings both arise as framings of a doubly primitive presentation, and thus the knots dual to both surgeries are simple.
It still remains to determine when a doubly primitive knot in $(S^1 \times S^2) \# L(p,q)$ where $p>1$ can have a second lens space surgery.  This is the core technical issue in the proof of Theorem~\ref{thm:main}.

\begin{remark}\label{rem:extragofksurg}
Both in \cite[Theorem 10]{BakerDoleshalHoffman} and in our proof of Theorem~\ref{thm:main}, the main challenge is reckoning with knots embedded in the fiber of a genus one fibered knot that have a lens space surgery along an integral slope other than the framing induced by the fiber. 
When the manifold is $S^3$, the key argument to address this situation in \cite{BakerDoleshalHoffman} appeals to the structure established by \cite{greene-lensspacerealization}.  When the manifold is $S^1 \times S^2$, the argument relies upon work of Kadokami-Yamada \cite{kadokamiyamada} of quite a different nature.  Here, when the manifold is $(S^1 \times S^2) \# L(p,q)$ for $p\geq 2$, the argument is yet again different.
\end{remark}

\begin{theorem}\label{thm:TN1+planar=simple}
    A non-trivial tunnel number one knot in a lens space with a planar rational Seifert surface is simple. 
\end{theorem}

\begin{proof}
    Let $K$ be a non-trivial tunnel number one knot in a lens space with planar rational Seifert surface.
    The only knot in $S^3$ with a planar rational Seifert surface is the trivial knot.
    Then since lens spaces are irreducible, the knot $K$ must have irreducible exterior. 
    
    If the boundary slope of the planar rational Seifert surface for $K$ is not longitudinal, then \cite[Theorem 1.1]{GLL} shows that $K$ is simple.  So we may assume the boundary slope is longitudinal.  It follows that $K$ admits surgery along this longitudinal slope to $S^1 \times S^2 \# N$ for some rational homology sphere $N$.  Since $K$ has tunnel number one, this manifold has Heegaard genus at most $2$.  Since Heegaard genus is additive under connected sum, $N$ is either $S^3$ or a lens space $L(r,s) \not \cong S^1 \times S^2$.

    When $N=S^3$, the results Theorem~\ref{thm:LMP} of \cite{LiMoriahPinsky}, the work of \cite{NegamiOkita} on wave-coherent manifolds and its application in \cite{BakerBuckLecuona}, and \cite[Theorem 10]{BakerDoleshalHoffman} which relies upon \cite{kadokamiyamada} imply that $K$ is simple.  When $N \neq S^3$, our Theorem~\ref{thm:main} implies that $K$ is simple.
\end{proof}

\begin{cor}
 Suppose a tunnel number one knot in a lens space with a planar rational Seifert surface admits a non-trivial lens space surgery.  Then the knot is either trivial or fibered, or is a simple knot of type (2) classified in Theorem~\ref{thm:GLLmainreducible} with $k=2$.
\end{cor}

\begin{proof}
    Let $K$ be a tunnel number one knot in a lens space with a planar rational Seifert surface. Suppose $K$ is neither trivial nor fibered.  Then $K$ admits a surgery to $S^1 \times S^2 \# N$ for some $N \neq S^3$.  By Theorem~\ref{thm:main}, $K$ is a simple knot classified in Theorem~\ref{thm:GLLmainreducible}.  If $K$ also admits a non-trivial lens space surgery, then Theorem~\ref{thm:main} further shows $K$ belongs to knots of type (2) in Theorem~\ref{thm:GLLmainreducible} with $k=2$.
\end{proof}

\begin{remark}
    There are non-trivial fibered knots in lens spaces with planar rational Seifert surfaces and a non-trivial lens space surgery. See \cite{BakerBuckLecuona} and \cite{kadokamiyamada}. 
\end{remark}



\subsection*{Acknowledgments}
We thank John Luecke for his interest in this work and useful feedback.  We also thank Luecke and his co-authors Joshua Greene and Shiyu Liang for sharing early versions of their preprint \cite{GLL}.

KLB has been partially supported by the Simons Foundation gift \#962034.

\subsection*{AI Declaration}
During the development of this work and this article, AI was only used for literature searches, proofreading, copyediting, and double checking the proofs.  Upon request, it has suggested a more concise approach to Proposition~\ref{prop:equivalentplats}, but I have left my original (albeit cludgy) proof for now.  The AI's approach may also provide a simple unified approach to the arguments discussed in Remark~\ref{rem:extragofksurg}.

\section{Background on 3-braids and continued fractions}
\label{sec:background}
Our proof of Theorem~\ref{thm:main} relies upon understanding which conjugates of a particular 3-braid have plat closures that are particular two-bridge links.  In preparation of this, here we review some presentations and normalizations of 3-braids and continued fraction expansions and their relations to two-bridge links.

There are many conventions for continued fractions and two-bridge links throughout the literature. (I've even used many different ones throughout my papers.)  Here we follow, and build upon, the conventions used in \cite{BakerBuckLecuona}.

\subsection{Forms of 3-braids}\label{sec:3braidsSCFE}
Let $B_3$ be the 3-strand braid group with standard positive generators $\sigma_1$ and $\sigma_2$, and let $\Delta = \sigma_1 \sigma_2 \sigma_1 = \sigma_2 \sigma_1 \sigma_2$ be the Garside element.  Note that $\Delta^2$ is central in $B_3$ where furthermore  $\Delta \sigma_1 = \sigma_2 \Delta$ and $\Delta \sigma_2 = \sigma_1 \Delta$.

Any 3-braid $\alpha \in B_3$ may be expressed in terms of these generators as a braidword 
\[\alpha = \sigma_1^{a_1} \sigma_2^{a_2} \sigma_1^{a_3} \dots \sigma_{[n]}^{a_n} \Delta^m\]
for a non-negative integer $n$, integers $a_i$ called the {\em exponents}, and an integer $m$.  Here $[i]\in \{1,2\}$ according to its parity.    We will call $n$ the {\em length} of the braidword, regardless of $m$.
Possibly $\alpha = \Delta^m$, a braidword of length $0$ with no exponents.   
To ease notation, let us express such a braidword as its {\em exponent sequence} \[(a_1, a_2, \dots, a_n; \delta^m)\]
where $\delta^m$ stands for the exponent sequence of $\Delta^m$.  If $m=0$ we may opt to omit $\delta^m$ from the exponent sequence.
A braidword is {\em reduced} if the exponents (if any) are non-zero, except for possibly $a_1$.  We allow $a_1=0$ as a matter of bookkeeping so that the braidword starts with the generator $\sigma_1$.   

Consider the following two basic operations of contractions and blowups on braidwords that preserve braids. 
When an exponent (other than $a_1$) is zero, then we have the following {\em contractions} of the exponent sequence:
\begin{align*}
    (\dots, a_{i-1}, 0, a_{i+1}, \dots; \delta^m) &\mapsto (\dots, a_{i-1} + a_{i+1}, \dots; \delta^m) \\
    (\dots, a_{n-1}, 0; \delta^m) &\mapsto (\dots, a_{n-1}; \delta^m)
\end{align*}
Evidently, any braidword for a braid may be contracted to a reduced braidword for the braid.

For a choice of $\epsilon =\pm1$, the braidword may also be altered by inserting $\Delta^\epsilon \Delta^{-\epsilon}$ between successive terms, sliding the latter $\Delta^{-\epsilon}$ to the end, and expressing the first in terms of the generators. This gives the following {\em blowups} of the exponent sequence:
\begin{align*}
    (\dots, a_{i}, a_{i+1}, \dots; \delta^m) &\mapsto (\dots, a_{i}-\epsilon, -\epsilon, a_{i+1}-\epsilon, \dots; \delta^{m+\epsilon}) \\
    (\dots, a_{n}; \delta^m) &\mapsto (\dots, a_n-\epsilon, -\epsilon, -\epsilon; \delta^{m+\epsilon})
\end{align*}

We say that a braidword for $\alpha \in B_3$ with exponent sequence $(a_1, a_2, \dots, a_n; \delta^m)$ is {\em alternating} if either $n=0$ or it is reduced and the exponents $a_i$ alternate in sign, excepting the exponent $a_1=0$.
\begin{lemma}\label{lem:braidaltnormalform}
    Any $\alpha \in B_3$ has an alternating braidword.
\end{lemma}
\begin{proof}
Any given $\alpha \in B_3$ has a reduced braidword with exponent sequence
$(a_1, a_2, \dots, a_n; \delta^m)$
where $a_i \neq 0$ for $i\geq2$.  
Among such braidwords, 
consider the lexicographic complexity $(n-c,n)$ where $n$ is the length of the braidword and $c \leq n$ is the largest index for which the subword $(a_1, \dots, a_c)$ is alternating.  In particular, the braidword is alternating if it has complexity $(0,n)$ for some $n$.  

If $n=0$, $n=1$, or $a_1=0$ with $n=2$, then the braidword is alternating.  So assume otherwise.
If the braidword is not alternating, then $n-c>0$ and the first instance of successive exponents of the same sign occurs with $a_c, a_{c+1}$.  Let $\epsilon= \operatorname{sgn}(a_c) = \operatorname{sgn}(a_{c+1}) =\pm1$.
Then, by a blowup,
we may rewrite the braidword to have exponent sequence 
\[(a_1, a_2, \dots, a_{c-1}, a_c-\epsilon, -\epsilon, a_{c+1}-\epsilon, \dots, a_n; \delta^{m+\epsilon})  \]
which has length $n+1$. We proceed to show that either this sequence represents a reduced braidword with smaller complexity or it contracts to a sequence that represents a reduced braidword with smaller complexity.  Hence we may repeat the argument again until we arrive at an alternating braidword.  There are several cases to consider now.  Bear in mind that $\operatorname{sgn}(a_{c-1}) \neq \epsilon = \operatorname{sgn}(a_c) = \operatorname{sgn}(a_{c+1})$.

If both $|a_c|>1$ and $|a_{c+1}|>1$, then the new exponent sequence alternates up through at least its $(c+2)$nd term now, so the complexity decreases.

If $a_c = \epsilon$ but $|a_{c+1}|>1$, then the exponent sequence contracts (by omitting the zeros and adding the adjacent terms) as
\[(a_1, a_2, \dots, a_{c-1}-\epsilon, a_{c+1}-\epsilon, \dots, a_n; \delta^{m+\epsilon})  \]
which has length $n-1$. Since $\operatorname{sgn}(a_{c-1})  \neq \epsilon = \operatorname{sgn}(a_{c+1}-\epsilon)$, this sequence alternates up through  at least its $c$th term.  So the complexity is now at most $(n-c-1,n)$.

If $a_{c+1} = \epsilon$ but $|a_{c}|>1$, then the exponent sequence contracts as
\[(a_1, a_2, \dots, a_{c-1}, a_c-\epsilon, a_{c+2}-\epsilon, \dots, a_n; \delta^{m+\epsilon})  \]
which has length $n-1$.  This sequence alternates up through at least its $c$th term, so its complexity decreases unless $a_{c+2}-\epsilon=0$.  However if $a_{c+2}-\epsilon=0$, we may contract again  to a sequence 
\[(a_1, a_2, \dots, a_{c-1}, a_c-\epsilon + a_{c+3}, a_{c+4}, \dots, a_n; \delta^{m+\epsilon})  \]
of length $n-3$ that alternates up through at least its $c-1$st term. If its $c$th term $a_c-\epsilon + a_{c+3}$ is zero, we must do another contraction producing the sequence
\[(a_1, a_2, \dots, a_{c-2}, a_{c-1}+a_{c+4}, a_{c+5},\dots, a_n; \delta^{m+\epsilon})  \]
of length $n-5$ that alternates up through at least its $(c-2)$nd term. Its $(c-1)$st term may be zero whereupon further contractions may again result in zeros needing more contractions.  If we do $k$ contractions from the initial rewrite, then the resulting sequence has length $n+1-2k$ and is alternating up through its $(c-k)$th term.  If no more terms are zero (other than possibly the first) after $k$ contractions in this manner, then the final sequence has complexity $((n+1-2k)-(c-k),n+1-2k) = (n+1-c-k,n+1-2k)$ which is smaller than $(n-c,n)$.  If a zero does result from the $k$th contraction that cannot be contracted, then the zero must be either the first term or the last term (i.e.\ the $(n+1-2k)$th term). If this zero is the first term, then $k=c$ and the complexity is at most $(n+1-2k,n+1-2k)$ which is smaller than $(n-c,n)$.  If this zero is the last term, then it can be dropped and the sequence is alternating.

If $a_c = a_{c+1} = \epsilon$, then the exponent sequence contracts   as 
\[(a_1, a_2, \dots, a_{c-1}-\epsilon+a_{c+2}, \dots, a_n; \delta^{m+\epsilon})\]
which has length $n-2$ and alternates to at least its $(c-2)$nd term. This only fails to represent a reduced braidword if $a_{c-1}-\epsilon+a_{c+2}=0$, but that leads to a further contraction.  We may then argue as in the previous case to eventually arrive at a sequence with smaller complexity.
\end{proof}

\subsection{Forms of continued fractions}
Any rational number $r \in \Q$ admits a {\em continued fraction expansion (CFE)}
\[ r  = [c_1, \dots, c_n]^- = c_1 - \frac{1}{c_2-\frac{1}{c_3-\frac{1}{\ddots - \frac{1}{c_{n-1}-\frac{1}{c_n}}}}}\]
of {\em length} $n$ for some integers $c_1, \dots, c_n$ called {\em coefficients}. 

We say a CFE is 
\begin{itemize}
\item {\em trim} if the first and last coefficients are neither $0$ nor $\pm1$, 
\item {\em alternating} if the coefficients are non-zero and alternate in sign, and 
\item {\em positive} if the first coefficient is positive.
\end{itemize}

\begin{lemma}\label{lem:trimposaltCFE}
    For coprime integers $p>q>0$, then the Euclidean algorithm provides a positive alternating CFE for $r$.  
    If, moreover, $p\geq 2q>0$, then the CFE is also trim. 
    \qed
\end{lemma}

This immediately yields:
\begin{lemma}
    Among the CFEs for $p/q$ and $p/(p-q)$ with coprime $p>q>0$, there is a unique trim positive alternating CFE. \qed
\end{lemma}


The following relations of CFEs are standard and straightforward to prove. 


\begin{lemma}[Relations of Continued Fractions]\label{lem:CFEmoves}
Suppose $a,b,c_i,p,q$ are integers with $p,q$ coprime and that $\dots$ indicates a finite, possibly empty, sequence of integers. Then we have the following relations and their inverses
\begin{align}  
\interbit{Blowup}
    p/q=[\dots, a, b, \dots]^-  &\mapsto [\dots, a\pm1, \pm1, b\pm1, \dots]^-=p/q \\
            p/q=[\dots, a]^-  &\mapsto [\dots, a\pm1, \pm1]^-=p/q \\
            p/q=[b, \dots]^-  &\mapsto [\pm1, b\pm1, \dots]^-=p/(q\mp p) \\
\interbit{Contraction}
    p/q=[\dots, a, 0, b, \dots]^-  &\mapsto [\dots, a+ b, \dots]^-=p/q \\
    p/q=[\dots, a, b, 0]^-       &\mapsto [\dots, a]^-=p/q \\
    p/q = [0, a, b, \dots]^- &\mapsto [b, \dots]^- = p/(q+ap)\\
\interbit{Reversal}
    p/q=[c_1, c_2, \dots, c_m]^- &\mapsto [c_m, \dots, c_2, c_1]^- =p/q^*\\
\interbit{Negation}
    p/q=[c_1, c_2, \dots, c_m]^-    &\mapsto [-c_1, -c_2, \dots, -c_m]^-=-p/q
\end{align}
where $q^*$ is some integer satisfying $qq^*\equiv 1 \mod p$.
%
%
\qed
\end{lemma}

\subsection{Equivalence classes of continued fractions}
We will be interested in the equivalence class of CFEs of rational numbers that represent homeomorphic lens spaces.

Recall that the lens space $L(p,q)$ is determined by two coprime integers $p,q$ as the result of $-p/q$ Dehn surgery on the unknot.  
If $p/q = [c_1, \dots, c_n]^-$ then this lens space may also be expressed as the result of surgery on a linear chain link of $n$ components where the $i$th component has surgery coefficient $-c_i$, see \cite{BakerBuckLecuona} for example.  Starting from the $n$th component, a sequence of slam dunks reduces this linear chain link surgery description to the unknot surgery description.

Reversing the orientation of $L(p,q)$ gives the lens space $-L(p,q)=L(-p,q)=L(p,-q)$.
Lens spaces $L(p,q)$ and $L(p',q')$ are homeomorphic if and only if $p' = \pm p$ and either $q'=\pm q \mod p$ or $qq' = \pm1 \mod p$ \cite{reidemeisterlensspaceclassificiation}.

For coprime integers $p,q$, let $[[p/q]]$ denote the set of all CFEs for all rational numbers $p'/q'$ for coprime integers $p',q'$ such that $p'=\pm p$ and either $q' = \pm q \mod p$ or $q' = \pm q^{-1} \mod p$.

\begin{lemma}\label{lem:canonicalchain}
    Up to reversal and negation, the equivalence class $[[r]]$ of CFEs for a rational number $r \in \Q$
    has a unique positive trim alternating CFE unless $r= \pm1$ or $0$.
\end{lemma}

\begin{proof}
    Let $r=p/q$ for coprime $p,q\in\Z$.
    We may assume $p>1$.
    Let $q_0$ be the mod $p$ residue of $q$ between $0$ and $p$. Then $[[r]]=[[p/q_0]]=[[p/(p-q_0)]]$. By Lemma~\ref{lem:trimposaltCFE}, there is a unique trim positive alternating CFE among the CFEs for $p/q_0$ and $p/(p-q_0)$. Its reverse is trim and alternating as well.  If it has odd length, then its reverse is also positive.  If it has even length, then the negation of its reverse is positive.
\end{proof}

\begin{lemma}\label{lem:trimposaltCFEforL0}
Suppose $0<d<q$ are coprime with $q\geq 3$.  Then $[[\frac{2q^2}{2dq+1}]]$ has the
trim positive alternating CFE 
either
\[ [b_1, \dots, b_\ell-1, -1, 1, -b_\ell, \dots, -b_1]^- \mbox{ if $\ell$ is odd}\]
or 
\[ [b_1, \dots, b_\ell, 1, -1, -1-b_\ell, \dots, -b_1]^- \mbox{ if $\ell$ is even}\] 
of length $2\ell+2$ where $[b_1, \dots, b_\ell]^-$ is a trim positive alternating CFE for either $q/d$ or $q/(q-d)$.
\end{lemma}
\begin{proof}
As $2(q-d)q+1 = 2q^2-2dq+1$ and $(2dq+1)(-2dq+1) = 2q^2(-2d^2)+1$, we may
observe that $[[\frac{2q^2}{2dq+1}]] = [[\frac{2q^2}{2(q-d)q+1}]]$.
So by replacing $d$ with $q-d$ if necessary, we may assume $q\geq2d$.  Then $q/d$ has a trim positive alternating CFE $[b_1, \dots, b_\ell]^-$. 
Following \cite[Lemma 3.3]{BakerBuckLecuona}, $\frac{2q^2}{2dq+1}$ then has CFE 
\[ [b_1, \dots, b_\ell, 2, -b_\ell, \dots, -b_1]^- \] 
which, after a blowup of Lemma~\ref{lem:CFEmoves}, becomes either 
\[ [b_1, \dots, b_\ell-1, -1, 1, -b_\ell, \dots, -b_1]^- \mbox{ if $\ell$ is odd}\]
or 
\[ [b_1, \dots, b_\ell, 1, -1, -1-b_\ell, \dots, -b_1]^- \mbox{ if $\ell$ is even}\]
of length $2\ell +2$.
Since $[b_1, \dots, b_\ell]^-$ is a trim positive alternating CFE, this one is too unless $\ell=1$ and $b_1=2$.  However in that case $q/d=[2]^-=2$ so that $q=2$ contrary to assumption.
\end{proof}

\subsection{Diagrams of two-bridge links}
\begin{figure}
    \centering
    \includegraphics[width=0.25\linewidth]{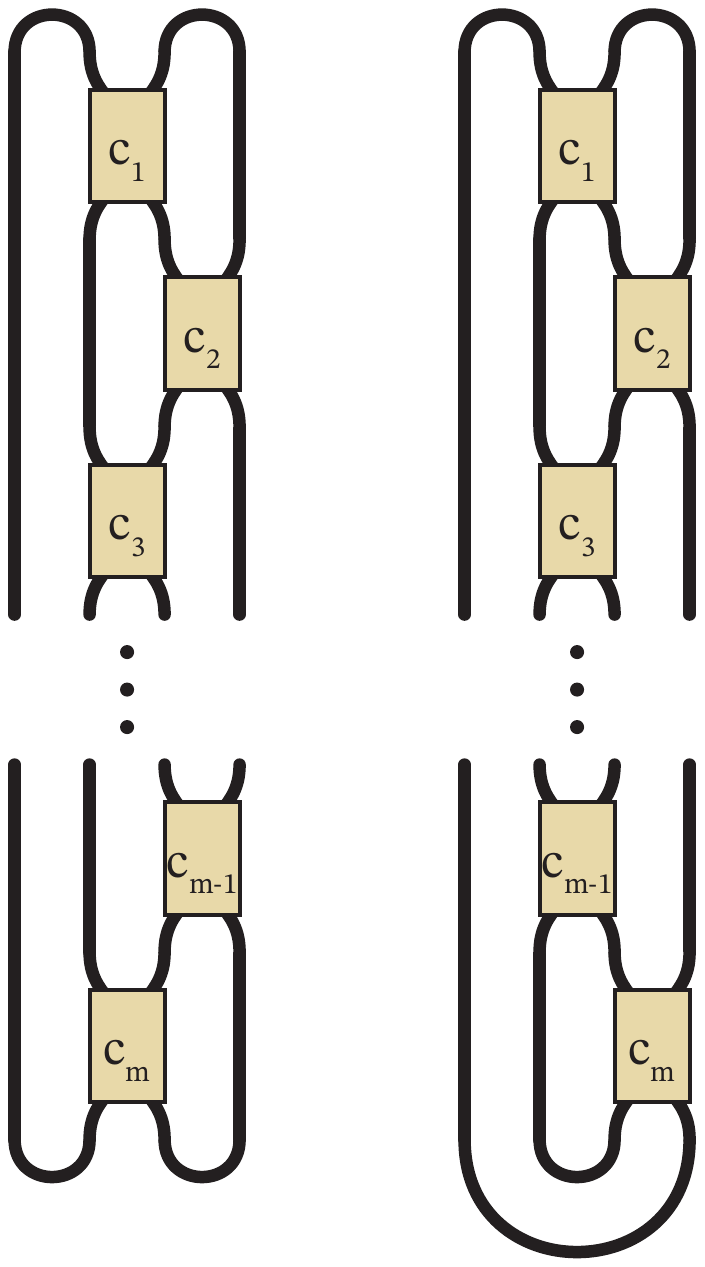}
    \caption{Diagrams $C(c_1, \dots, c_m)$ for $m$ odd (left) or even (right).}
    \label{fig:2bridgediagrams}
\end{figure}

A rational number $p/q$ with coprime $p,q \in \Z$ determines the two-bridge link $B(p/q)$.
The two-bridge link $B(p/q)$ admits a diagram of the form $C(c_1, \dots, c_m)$ as shown in Figure~\ref{fig:2bridgediagrams} 
corresponding to a continued fraction $[c_1, \dots, c_m]^-$ for $p/q$.  Notably, this is also the plat closure of the $3$-braid with exponent sequence $(c_1, \dots, c_m)$.  The lens space $-L(p,q)$ is the double branched cover of the two-bridge link $B(p/q)$.

The equivalence of oriented two-bridge links was shown by Schubert \cite{schubert} while the unoriented equivalence followed from the classification of lens spaces by Reidemeister \cite{reidemeisterlensspaceclassificiation}; see
 \cite[Theorem 12.6]{BurdeZieschang}.
\begin{theorem}\label{thm:equivalenttwobridge}
    Two-bridge links $B(p/q)$ and $B(p'/q')$ with $p,p' \geq 0$ are isotopic as unoriented links if and only if $p=p'$ and $q' \equiv q^{\pm1} \mod p$. 

    They are homeomorphic as unoriented links if and only if $p=p'$ and $q' \equiv \pm q^{\pm1} \mod p$.
    \qed
\end{theorem}

Given how the relations of Lemma~\ref{lem:CFEmoves} affect the rational numbers represented by the continued fractions, Theorem~\ref{thm:equivalenttwobridge} immediately gives:
\begin{lemma}\label{lem:twobridgeCFEmoves}
Two-bridge links with diagrams corresponding to continued fractions equated by the relations of Lemma~\ref{lem:CFEmoves} are homeomorphic. \qed
%
\end{lemma}

When the coefficients are non-zero and alternate in sign, $C(c_1, \dots, c_m)$ is a non-split reduced alternating diagram for the two-bridge link.
If we further assume $|c_1|\geq 2$ and $|c_m|\geq 2$, then we say the diagram $C(c_1, \dots, c_m)$ is {\em trim}.  By mirroring if needed, from Lemma~\ref{lem:trimposaltCFE} it follows that
\begin{lemma}\label{lem:trimalt2bridge}
    Every two-bridge link other than the unknot and the unlink admits a trim alternating diagram.
\end{lemma}


With a few notational changes, such as using the negative continued fraction and taking both $|c_1| \geq 2$ and $|c_m|\geq 2$ instead of insisting that $m$ is odd,  \cite[12.13 Proposition]{BurdeZieschang} effectively gives the following.

\begin{lemma}\label{lem:alternatingnormalform}
Two trim alternating diagrams $C(c_1, \dots, c_m)$ and $C(c'_1, \dots, c'_{m'})$ represent homeomorphic two-bridge links if and only if $m=m'$ and 
either $c_i = c'_i$ for all $i$, $c_i = c'_{m+1-i}$ for all $i$, $c_i = -c'_i$ for all $i$, or $c_i = -c'_{m+1-i}$ for all $i$.  \qed



\end{lemma}

\subsection{On lens spaces containing genus one fibered knots}

From \cite[Theorem 1.7 \& Corollary 1.10]{GLL}, if a lens space contains a non-fibered knot with a planar rational Seifert surface, then the lens space is diffeomorphic to $L(kq^2,kdq+ 1)$ for some  integer $k>1$ and coprime $q>d>0$.  Here we determine which of these lens spaces contain a genus one fibered knot.

\begin{lemma}\label{lem:gofkinspecialens}
    For integers $k>1$ and coprime $q>d>0$, the lens space $L(kq^2,kdq+ 1)$ contains a genus one fibered knot if and only if $(k,q,d) \in \{(3,2,1), (2,q,1), (2,q,q-1)\}$.
\end{lemma}

\begin{proof}
    If a lens space contains a genus one fibered knot, then it is homeomorphic to a lens space $L(p,m)$ with $0<m<p$ where either $m=1$ or has a positive alternating CFE as $[r,-2,s]^-$ or $[r,-1,1,-s]^-$ for some positive integers $r,s$. This is proven in \cite{Baker-CGOFKILS}, though with different conventions. In particular, these CFEs fail to be trim only if $r=1$ or $s=1$, and any trim positive alternating CFE for this homeomorphism class of lens spaces has length at most $4$.

    From the proof of \cite[Lemma 3.3]{BakerBuckLecuona}, if $[b_1, \dots, b_\ell]^-$ is any CFE for $q/d$ then
    \[\frac{kq^2}{kdq+1} = [b_1, \dots, b_\ell, k ,-b_\ell, \dots, -b_1]^-.\]
    Take  $[b_1, \dots, b_\ell]$ to be the positive alternating CFE for $q/d$ with $|b_\ell|\geq 2$ (which exists by Lemma~\ref{lem:trimposaltCFE} and Lemma~\ref{lem:CFEmoves}(2)).  Then we can produce via Lemma~\ref{lem:CFEmoves}(1) the positive alternating CFEs
    \[\frac{kq^2}{kdq+1} = [b_1, \dots, b_\ell-1, -1, k-1 ,-b_\ell, \dots, -b_1]^- \quad \mbox{ if $b_\ell \geq 2$}\]
    and 
    \[\frac{kq^2}{kdq+1} = [b_1, \dots, b_\ell, k-1,-1 ,-b_\ell-1, \dots, -b_1]^- \quad \mbox{    if $b_\ell \leq-2$.}\]
    of length $2 \ell +2$.  
    
    Assume $L(kq^2,kdq+1)$ contains a genus one fibered knot.  Hence it has a positive alternating CFE of the form $[r,-2,s]^-$ or $[r,-1,1,-s]^-$.  In particular any trim positive alternating CFE for the homeomorphism class of this lens space has length at most $4$. We have three cases to consider.

    (1) Suppose $b_1>1$. Then, unless $b_1 = b_\ell = 2$, these give the trim positive alternating CFE of length $2 \ell +2$ for the equivalence class $[[\frac{kq^2}{kdq+1}]]$.  Thus we must have $\ell=1$ whence $d=1$ and $q = b_1$.  So this CFE is $[q-1, -1, 1, -q]$ and it follows that $k=2$.

    (2) Suppose $b_1 = 1$.  Then $\ell \geq 2$ since $|b_\ell|\geq 2$.  Lemma~\ref{lem:CFEmoves}(2)\&(3) then each apply once to yield a trim alternating CFE of length $2\ell \geq 4$.  After an application of Lemma~\ref{lem:CFEmoves}(7) or (8) if needed, this is a trim positive alternating CFE of length $2\ell\geq 4$. Thus we must have $\ell=2$ so that $-b_2\geq 2$ and $q/d = [1,b_2]^-$ whence $q= 1-b_2 \geq 3$ and $d=-b_2 = q-1$. Then since $(k(q-1)q+1)(kq+1) \equiv 1 \mod kq^2$, $L(kq^2,k(q-1)q+1)$ is homeomorphic to the lens space $L(kq^2,kq+1)$ where case (1) applies to show $k=2$.

   (3) If $b_1=b_\ell = 2 = q/d$ then $d=1$, $q=2$, and we have the positive alternating CFE $[1,-1,k-1,-2]^-$.  However Lemma~\ref{lem:CFEmoves}(3)\&(7) also apply to produce the trim positive alternating CFE $[2,-(k-1),2]^-$.  In these two forms taking $k=2$ or $k=3$ respectively give positive alternating CFEs that match one of the desired forms.  When $k\geq 4$, these CFEs are positive and alternating, but neither match the desired form.
   
\medskip

    For the converse, first note that $L(kq^2, k(q-1)q+1) \cong L(kq^2,kq+1)$ since $(k(q-1)q+1)(kq+1) \equiv 1 \mod kq^2$. So if $L(kq^2, kdq+1)$ contains a genus one fibered knot when $d=1$, it also does when $d=q-1$.
    Now if $(k,q,d)= (2,q,1)$, then $q/d =q/1 = [q]^-$ and $\frac{kq^2}{kdq+1}=\frac{2q^2}{2q+1} = [q-1, -1, 1 ,-q]^-$.  Hence $L(2q^2, 2q+1)$ contains a genus one fibered knot.
    If $(k,q,d)= (3,2,1)$, then $\frac{kq^2}{kdq+1}=\frac{12}{7}$,  $L(12,7) \cong L(12,5)$, and $\frac{12}{5}=[2,-2,2]^-$.  Hence $L(12,5)$ and $L(12,7)$ contain a genus one fibered knot.
\end{proof}    

    

\section{Proof of Main Theorem}
\label{sec:proofofmain}

\begin{lemma}\label{lem:qatleast3}
    Let $K$ be a knot in a lens space that has a planar rational Seifert surface with $q$ boundary components and longitudinal boundary slope.  
    \begin{itemize}
        \item If $q=1$, then $K$ is a trivial knot.  
        \item If $q=2$, then $K$ is a simple knot classified in \cite[Lemma 6.3]{BakerBuck}. 
    \end{itemize}
\end{lemma}

\begin{proof}
As the boundary slope is longitudinal, if $q=1$ then $K$ bounds a disk and hence is a trivial knot.  
If $q=2$, then its rational Seifert surface $Q$ is an annulus whose two boundary components are coherently oriented longitudes as they meet $K$.  Thus $Q \cup K$ forms an embedded Klein bottle in the lens space in which $K$ is a non-separating, orientation-preserving curve.  Consequently the lens space Seifert fibers over $\RP^2$ with $K$ as a regular fiber.  Then \cite[Lemma 6.3]{BakerBuck} shows that $K$ is a simple knot.  
\end{proof}

\begin{theorem}
\label{thm:main}
    Let $K$ be a non-trivial tunnel number one knot in a lens space $Y$.  Suppose $K$ admits a surgery to $(S^1 \times S^2) \# N$ where $N \not \cong S^3$.  Then $K$ is a simple knot classified in Theorem~\ref{thm:GLLmainreducible}.

    Moreover, if $K$ also has another non-trivial surgery to a lens space, then $K$ is a simple knot of type (2) classified in Theorem~\ref{thm:GLLmainreducible} with  $k=2$.  In particular, up to diffeomorphism, $K$ is the simple knot in the $\pm2q$th homology class in  $Y=L(2q^2, 2dq+1)$ and has both an orientation-reversing cosmetic surgery and a surgery to $(S^1\times S^2)\#L(2,1)$.  
\end{theorem}

\begin{proof}
Since $K$ has tunnel number one, $K(\lambda) = (S^1 \times S^2) \# N$ must have Heegaard genus at most 2.  Since Heegaard genus is additive under connected sum, $N$ is a lens space.   Notably, since the exterior of $K$ is a rational homology solid torus, the summand $N$ cannot also be $S^1 \times S^2$. (The exterior would fail to be a rational homology solid torus only  if $K$ were a knot in a ball in the lens space $S^1 \times S^2$. However such a knot would have tunnel number one only if it were trivial.) Then   
\cite[Theorem 1.7 \& Corollary 1.10]{GLL} implies that $\lambda$ must be the longitudinal boundary slope of a planar rational Seifert surface for $K$. Let $q$ be the number of boundary components of such a rational Seifert surface. By Lemma~\ref{lem:qatleast3} we may assume $q \geq 3$.  This also implies that $K$ cannot be contained in a ball and therefore has irreducible exterior.



\medskip

As in the hypothesis of the theorem, let $K$ be a tunnel number one knot in a lens space $Y$ with meridian $\mu$.  Suppose that $K$ admits a longitudinal surgery along the slope $\lambda$ to the non-prime manifold $(S^1 \times S^2) \# N$.  As established above, since $K$ has tunnel number one, then $N$ is a finite order lens space.  As the knot $K^*$ in $Y^*=(S^1 \times S^2) \# N$ dual to the surgery on $K$ has the same exterior as $K$, it too has irreducible exterior.  Then, by Theorem~\ref{thm:LMP}, $K^*$ admits a doubly primitive presentation either with its framing by $\mu$ or with an adjacent framing.  

Let $\mu_0$ be the framing of $K^*$ by this doubly primitive presentation.  Then $\mu_0$-surgery on $K^*$ yields a simple knot $K_0$ in a lens space $Y_0$ by \cite[Lemma 17]{Baker-Cabling}. 
Then \cite[Theorem 1.2]{GLL} shows that, up to homeomorphisms, there are integers $k \geq 2$ and $0<d_0<q$ with $\gcd(d_0,q)=1$ such that $N=L(k,1)$, $Y_0 = L(kq^2, kd_0q+1)$, and in $H_1(Y_0)$ either 
\begin{itemize}
    \item[(1)] $\pm[K_0] = kd_0q[C_0]$ or 
    \item[(2)] $\pm[K_0]=kq[C_0]$. 
\end{itemize} 
Here $C_0$ is a particular core of one of the Heegaard solid tori of $Y_0$, cf. \cite[Definition 2.2]{GLL}. 

Note that if $d_0 = q-1$ or $1$ in type (1), then $kd_0q \equiv \pm kq \mod kq^2$ so $K_0$ belongs to type (2) as well.




\smallskip
If $\mu=\mu_0$ so that $(Y_0,K_0) = (Y,K)$, then we are done.  So we assume otherwise that $\mu \neq \mu_0$.  Then, being a framing of $K^*$ adjacent to the doubly primitive framing $\mu_0$, $\mu$ must be distance $1$ from both $\mu_0$ and the meridian $\lambda$ of $K^*$.  In particular, $K$ and $K_0$ are surgery dual knots in lens spaces with rational planar Seifert surface that also admit a surgery to $(S^1 \times S^2) \# L(k,1)$.  Moreover $K_0$ is a simple knot and thus classified by Theorem~\ref{thm:GLLmainreducible} as type (1) or (2).  We wish to conclude that $K$ is simple as well.  This will follow from showing for type (2) that $k=2$ and for type (1) that $k=2$ with $d=1$ or $d=q-1$.

Let $X_K=Y \cut \nbhd(K)$ be the exterior of $K$.  Then $X_K(\mu)=Y$, $X_K(\mu_0) = Y_0$, and $X_K(\lambda)=(S^1 \times S^2) \# L(k,1)$.   

\smallskip

{\bf Suppose $K_0$ belongs to type (2).} 

Then $K_0$ is a certain cable of winding number $k$ of a torus knot arising as the double branched cover of the arc in Figure~\ref{fig:2bridgebandingtypes}(Lower), cf.\ \cite[Figure 14, Right]{GLL}.  As shown in Figure~\ref{fig:bandtomonty}, the adjacent half-twisted banding on that arc (lifting to the $\mu$-surgery) produces a Montesinos link with $3$ rational tangle summands.  Let us presently use the standard Montesinos coordinates to discuss these rational tangle summands. One of these must be an integral tangle for this link to be a two-bridge link.  The middle tangle is a $[0,1,k]^-=[-1,k-1]^-=-k/(k-1)$ tangle, and thus it is integral only if $k=2$.  Since the upper and lower tangles are mirrors, if one is integral, then both are and they will cancel each other out to provide the numerator closure of the middle tangle.  In fact, we can trace this back to before the banding and observe that the initial arc is an arc on the $(2,k)$-torus link that bounds an embedded bigon with a subarc of the link.  Hence $K_0$, the lift of this arc, is a trivial knot in $Y_0=L(k,1)$ as it bounds the disk that is the lift of the bigon. Thus if $K_0$ is non-trivial we must have $k=2$.  

Then with $k=2$, we are in the situation of Figure~\ref{fig:dis1andkis2}(Right) where the banding yields a link and dual arc that is a mirrored copy of the original link and arc.
Hence $(Y,K)$ is the mirror of $(Y_0,K_0)$.  Thus $K$ is simple too.

\begin{figure}
    \centering
    \includegraphics[width=0.6\linewidth]{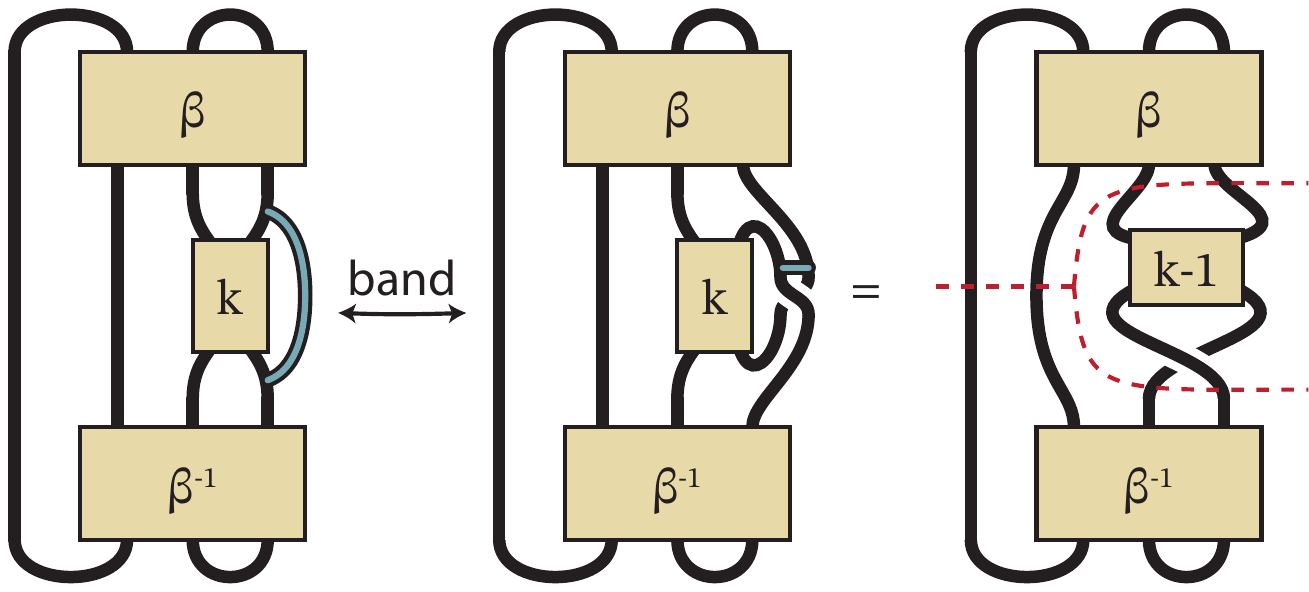}
    \caption{A banding with a half-twist along an arc of type (2) yields a Montesinos link of length $3$.  The dotted red arcs divide the link into three rational tangles.  If $k\geq 3$ the middle rational tangle is not integral.}
    \label{fig:bandtomonty}
\end{figure}

\smallskip

{\bf Suppose $K_0$ belongs to type (1).} 

We will quickly see that $k=2$, so our primary objective here is to show that $d_0 =q-1$ or $1$ so that it also belongs to type (2).

With $K_0$ in case (1), $K^*$ is a knot in the fiber of a genus one fibered knot $J^*$ in $(S^1 \times S^2) \# L(k,1)$ framed by $\mu_0$.  Since $\mu$ has distance $1$ from both $\mu_0$ and the meridian $\lambda$ of $K^*$, doing $\mu$-surgery on $K^*$ causes a Dehn twist in the monodromy of $J^*$ yielding a genus one fibered knot $J$ in $Y$ for which $K$ lies in a fiber.

 \cite[Theorem 1.9]{GLL} shows that $K$ is homologous in $Y$ to a simple knot with a planar rational Seifert surface having surgery to $(S^1 \times S^2) \# N'$ for some lens space $N'$ of order $k$.
\cite[Corollary 1.10]{GLL} shows that there is an integer $0<d<q$ with $(d,q)=1$ such that $N=L(k,1)$, $Y= L(kq^2, kdq+1)$, and in $H_1(Y)$ either 
\begin{itemize}
    \item[(1)] $\pm[K] = kdq[C]$ or 
    \item[(2)] $\pm[K]=kq[C]$ 
\end{itemize} 
where $C$ is a particular core of one of the Heegaard solid tori.
 
By Lemma~\ref{lem:gofkinspecialens}, $L(kq^2, kdq+1)$ contains a genus one fibered knot only if $(k,q,d) \in \{(3,2,1), (2,q,1), (2,q,q-1)\}$.  Since we may assume $q\geq 3$ by Lemma~\ref{lem:qatleast3}, we may discount $(3,2,1)$.  Then it follows that $k=2$, and by a further homeomorphism we may take $d=1$.  Hence $N=L(2,1)$, $Y\cong L(2q^2,2q+1)$, and $Y_0 \cong L(2q^2, 2d_0 q +1)$.


\begin{figure}
    \centering
    \includegraphics[width=0.4\linewidth]{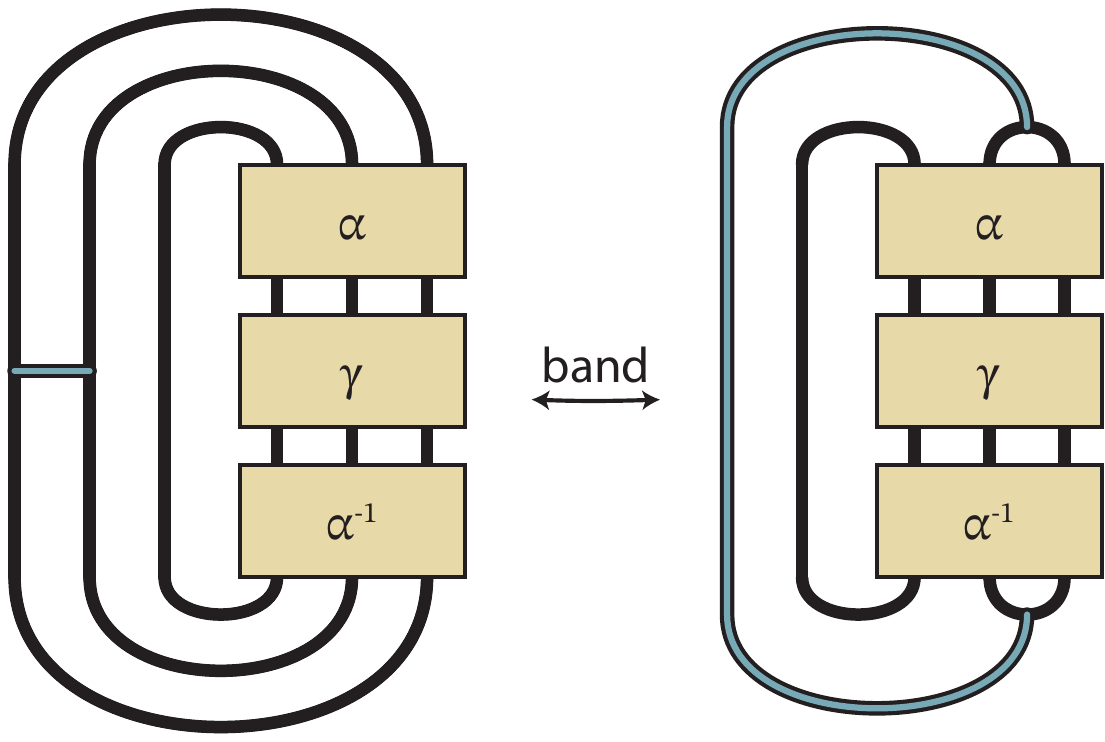}
    \caption{A banding between the braid closure and plat closure of $\alpha \gamma \alpha^{-1}$.}
    \label{fig:conjugatebraidsand2bridge}
\end{figure}

By \cite{Baker-CGOFKILS}, this lens space $Y=L(2q^2,2q+1)$ has a unique genus one fibered knot $J$ and it projects to the axis $A$ of the closure of a 3-braid $\gamma = \sigma_1^q \sigma_2^{-2} \sigma_1^{-q} \sigma_2$ with exponent sequence $(q,-2,-q,1)$ under the double branched covering map $Y \to S^3$.  The fibration of the exterior of the axis $A$ by disks with 3 marked points lifts to the fibration of the exterior of $J$ by once-punctured tori.  Since any essential curve in one of these once-punctured torus fibers may be isotoped to be invariant under the induced involution, the knot $K$ descends to an embedded arc in the quotient punctured disk joining two of these three marked points.  

This arc may be straightened out to the arc left invariant by $\sigma_2$ at the expense of conjugating the braid $\gamma$.
That is, for some braid $\alpha \in B_3$, we may assume $K \subset Y$ is represented by the arc $a$ in the closure of the braid $\alpha \gamma \alpha^{-1}$  as shown in Figure~\ref{fig:conjugatebraidsand2bridge}.  

Then surgery on $K\subset Y$ along the framing by the once-punctured torus fiber of $J$ in which it lies can be viewed via the Montesinos trick as a banding of the braid closure of $\alpha \gamma \alpha^{-1}$ along the arc $a$ as framed by the quotient disk.   This banding results in the two-bridge link $L_a$ that is the plat closure of the braid $\alpha \gamma \alpha^{-1}$ as also shown in Figure~\ref{fig:conjugatebraidsand2bridge}.


\medskip

The double branched cover of this two-bridge link $L_a$ must be homeomorphic to our lens space $Y_0 = L(2q^2, 2d_0q+1)$ which is the double branched cover of the two-bridge link $L_0 = B(\frac{2q^2}{2qd_0+1})$. 
Hence the links $L_a$ and $L_0$ must be equivalent up to mirroring via Reidemeister's classification of lens spaces \cite{reidemeisterlensspaceclassificiation} and Theorem~\ref{thm:equivalenttwobridge}.
By Proposition~\ref{prop:equivalentplats} below, if $L_a \cong L_0$, then we must have $d_0=1$ or $q-1$.  Hence our knot $K_0$ belongs to type (2) as well, and the rest of the results then follow.
\end{proof}

\section{Equivalence of certain plats}
\label{sec:equivalenceofplats}

\begin{prop}\label{prop:equivalentplats}
    Let $L_a$ be the plat closure of the 3-braid $\alpha \gamma \alpha^{-1}$ where
     $\gamma$ has exponent sequence $(q,-2,-q,1)$ with $q \geq 3$.
     Let $L_0$ be the two-bridge link $B(\frac{2q^2}{2qd_0+1})$ where $0<d_0<q$ and $\gcd(d_0,q)=1$.
    If $L_a \cong L_0$, then $d_0=1$ or $q-1$.
\end{prop}

\begin{proof}
By a homeomorphism of $L_0$, using that $(1+2d_0q)^{-1} \cong 1-2d_0q \mod 2q^2$ and sending $d_0$ to $q-d_0$, we may assume $0<2d_0\leq q$.
Then, by Lemma~\ref{lem:trimposaltCFEforL0},  the two-bridge link has a trim positive alternating CFE given as either
\[ [b_1, \dots, b_\ell-1, -1, 1, -b_\ell, \dots, -b_1]^- \mbox{ if $\ell$ is odd}\]
or 
\[ [b_1, \dots, b_\ell, 1, -1, -b_\ell-1, \dots, -b_1]^- \mbox{ if $\ell$ is even}\]
where $[b_1, \dots, b_\ell]^-$ is a trim positive alternating CFE for $q/d_0$.  
If $\ell=1$ then $q/d_0 = [b_1]^-$ so that $d_0=1$ and we are done.  So assume $\ell\geq 2$.  We will then find contradictions to having $L_a \cong L_0$.

If $L_a \cong L_0$, then any trim alternating CFE for $L_a$ is equivalent to one of the above for $L_0$ up to reversal and negation by Lemmas~\ref{lem:canonicalchain} and \ref{lem:alternatingnormalform}.
In particular, if $L_a \cong L_0$
then any trim alternating CFE $[c_1, \dots, c_m]^-$ for $L_a$ must satisfy the following three properties.
\begin{itemize}
    \item {\bf even length:} $m$ is even and at least $6$,
    \item {\bf central ones:} $\{c_{m/2}, c_{m/2+1}\} = \{+1, -1\}$, and
    \item {\bf outer anti-symmetry:} $c_{m+1-i} = -c_i$ for $i=1, \dots,  m/2-2$.
\end{itemize}

\medskip

\noindent
{\bf Assumption ($\star$):} Among alternating braidwords representing $3$-braids $\alpha'$ such that 
\[\alpha' \gamma {\alpha'}^{-1} = \sigma_2^N \alpha \gamma \alpha^{-1} \sigma_2^{-N}\]
for some $N \in \Z$, 
assume the shortest length is $n$.  In particular, let
\( \hat{\alpha} = \sigma_1^{a_1} \sigma_2^{a_2} \dots \sigma_{[n]}^{a_n} \Delta^t\)
be such a braidword.

\medskip
Then, as $L_a$ is the plat closure of $\hat{\alpha} \gamma \hat{\alpha}^{-1}$ as well as of $\alpha \gamma \alpha^{-1}$, $L_a$ admits the following CFEs.

\noindent
If $n+t$ is even:
\[ [a_1, \dots, a_n, q, -2, -q, 1, 0, -a_n, \dots, -a_{1}]^- 
=[a_1, \dots, a_n, q, -1, 1, 1-q, 1-a_n, \dots, -a_{1}]^- 
\]
If $n+t$ is odd:
\[ [a_1, \dots, a_n, 0, q, -2, -q, 1, -a_n, \dots, -a_{1}]^-  
=[a_1, \dots, a_n + q, -1, 1, -q+1, 1, -a_n, \dots, -a_{1}]^- 
\]

\begin{claim}\label{claim:alphatrim}
    $|a_1|\geq 2$ unless $n=1$.
\end{claim}

\begin{proof}
Assuming $n>1$ we obtain the following contradictions to Assumption ($\star$).

    If $a_1 = 0$, then the shorter alternating braidword 
    \(\hat{\alpha}_0 = \sigma_1^{a_3} \sigma_2^{a_4} \dots \sigma_{[n]}^{a_n} \Delta^t\)  satisfies 
    \[\hat{\alpha}_0 \gamma \hat{\alpha}_0^{-1} = \sigma_1^0 \sigma_2^{N-a_2} \alpha \gamma \alpha^{-1} \sigma_2^{-N+a_2}\sigma_1^0.\]

    If $a_1 = 1$, then the shorter alternating braidword
    \(\hat{\alpha}_1 = \sigma_1^{a_2-1} \sigma_2^{a_3} \dots \sigma_{[n+1]}^{a_n} \Delta^{t+1}\) 
    satisfies
    \[\hat{\alpha}_1 \gamma \hat{\alpha}_1^{-1} = \sigma_1^0\sigma_2^{N+1} \alpha \gamma \alpha^{-1} \sigma_2^{-N-1}\sigma_1^0\] 
    since
          \[\hat{\alpha}_1 
            = \sigma_1^{a_2-1} \sigma_2^{a_3} \dots \sigma_{[n+1]}^{a_n} \Delta^{t+1} 
            = \Delta \sigma_2^{a_2-1} \sigma_1^{a_3} \dots \sigma_{[n]}^{a_n} \Delta^{t}
            = (\sigma_2 \sigma_1 \sigma_2) \sigma_2^{a_2-1} \sigma_1^{a_3} \dots \sigma_{[n]}^{a_n} \Delta^{t}
            = \sigma_2 \hat{\alpha}.\]   
    The case $a_1=-1$ is similar.
\end{proof}

We now aim to transform the associated CFE of $L_a$ in each of the two cases above into a trim alternating form so that we may compare it with the associated trim alternating CFE of $L_0$.  Then Lemma~\ref{lem:alternatingnormalform} enables us to constrain when $\hat{\alpha}$ permits $L_a$ to be equivalent to $L_0$.  In particular, if the trim alternating CFE for $L_a$ fails to have any of the above three bulleted properties, it is not equivalent to $L_0$.

We indicate in Tables~\ref{tab:eventype} and \ref{tab:eventypeterminal} for $n+t$ even and in Tables~\ref{tab:oddtype} and \ref{tab:oddtypeterminal} how these coefficient sequences can be transformed through applications of Lemma~\ref{lem:CFEmoves} into alternating CFEs given certain assumptions on the coefficients $(a_1, \dots, a_n)$.  These will typically be trim alternating CFEs since we may assume $|a_1|\geq 2$ unless $n=1$ by Claim~\ref{claim:alphatrim}.

Here we use colored underscores to convey the signs of coefficients: \ulpos{green} indicates positive, \ulneg{red} indicates negative, and \ulunk{blue} indicates a value of indeterminate sign.  A sequence that alternates red and green is alternating. When a transformation of a sequence reaches a blue term that interrupts what would otherwise be alternating, we then consider several assumptions on the coefficient $a_i$ of that term and continue the transformations.  

In Tables~\ref{tab:eventype} and \ref{tab:oddtype}, when $n$ is suitably long that the transformations do not involve the coefficient $a_1$ or $-a_1$ at the head or tail of the CFE for $L_a$, we arrive at trim alternating CFEs except when certain {\em exceptional sequences} appear in the final several coefficients of the exponent sequence of $\hat{\alpha}$.  These trim alternating CFEs, however, all fail either the {\bf central ones} or the {\bf outer anti-symmetry} property.  Hence $\hat{\alpha}$ must have one of these exceptional sequences.  Further below, we address these exceptional sequences.

For edge cases, when $n$ is small, Tables~\ref{tab:eventypeterminal} and \ref{tab:oddtypeterminal} address when the transformations encounter the coefficient $a_1$ or $-a_1$ at the head or tail of the CFE for $L_a$.  In these cases, while the alternating CFE presented might not be trim, the reduction to being trim 
(using inverse blowups of Lemma~\ref{lem:CFEmoves}) would only shorten the length, yielding CFEs of length less than $6$.  The only exception is when $n=1$ and the CFE presented is a trim alternating CFE of length $6$, but then it fails the {\em outer anti-symmetry} property.

We have left the steps producing these tables to the reader. (Both writing them out here and verifying what's written would be tortuous for us all.) The proof of Lemma~\ref{lem:gofkinspecialens} gives an idea of the kind of argument.
As an illustration of method, let us examine the first row of each Tables~\ref{tab:eventype} and~\ref{tab:oddtype}.
Observe that since $q\geq3$ and $\hat{\alpha}$ is alternating with $|a_1|\geq 2$, the latter CFE in each case above is close to being trim alternating. Indeed, as shown in the first rows of these tables, if either $n+t$ is even and $a_n<0$ or $n+t$ is odd and $a_n >0$ then the CFE is trim alternating of length $m=n+4$.  However, in these cases, the CFE fails the {\bf outer anti-symmetry} property at its $n$th term.   Hence, if we are to have $L_a \cong L_0$, we must have $a_n>0$ when $n+t$ is even and $a_n<0$ when $n+t$ is odd.  These cases are then addressed in the rest of the tables.

\medskip

As we now detail, these exceptional sequences imply the existence of a shorter alternating braidword than that of $\hat{\alpha}$ which contradicts Assumption ($\star$).

\smallskip
{\bf When $n+t$ is even} the exceptional sequence
in Table~\ref{tab:eventype} occurs with the coefficients 
    \[(a_{n-4},a_{n-3},a_{n-2}, a_{n-1}, a_{n}) = (q-1,-1,1,-q+1,1).\] 
So suppose $\hat{\alpha}$ has this exceptional sequence in its braidword.  That is, suppose $\hat{\alpha}$ has the exponent sequence 
\[ (a_1, \dots, a_{n-5}, q-1,-1,1,-q+1,1; \delta^t). \]
Then let $\hat{\alpha}_0 = \hat{\alpha} \gamma^{-1}$ 
so that 
\[\hat{\alpha}_0 \gamma \hat{\alpha}_0^{-1} = \hat{\alpha} \gamma \hat{\alpha}^{-1} = \sigma_1^0\sigma_2^N \alpha \gamma \alpha^{-1} \sigma_2^{-N}\sigma_1^0 \]
 and $\hat{\alpha}_0$ has a braidword with coefficient sequence
\[(a_1, \dots, a_{n-5}, q-1,-1,1,-q+1,1, 0 , -1, q, 2, -q; \delta^t).\] 
This braidword contracts to one with the sequence
\[(a_1, \dots, a_{n-5}, q-1,-1,1,1, 2, -q; \delta^t)\]
which blows up and blows down (the inverse of a blowup) to
\[(a_1, \dots, a_{n-5}, q,1,1, -q; \delta^t)\]
and rewrites as
\[(a_1, \dots, a_{n-5}+1, 1; \delta^t).\]
Since $a_n>0$ and the original braidword for $\hat{\alpha}$ was alternating, $a_{n-5}<0$.  Then one of three possibilities must occur.  
\begin{itemize}  
\item If $a_{n-5}\leq -2$, then this new braidword for $\hat{\alpha}_0$ is trim alternating with length $n-4$.
\item Otherwise $a_{n-5} = -1$ so that $a_{n-5}+1=0$.     
     \begin{itemize}
         \item  Then if $n\geq 7$ so that $a_{n-6}$ exists, $\hat{\alpha}_0$ has trim alternating braidword $(a_1, \dots, a_{n-6}+1; \delta^t)$ with length $n-6$.
         \item Otherwise $n=6$ so that $\hat{\alpha}_0$ has alternating braidword $(0,1;\delta^t)$ with length $2=n-4$ (which Claim~\ref{claim:alphatrim} further shortens to just $(\delta^t)$).
     \end{itemize}
\end{itemize}
Each of these outcomes contradict Assumption ($\star$).

{\bf When $n+t$ is odd} the exceptional sequence in Table~\ref{tab:oddtype} occurs with the coefficients 
    \[(a_{n-3},a_{n-2}, a_{n-1}, a_{n}) = (q,-1,1,-q).\] 
So suppose $\hat{\alpha}$ has this exceptional sequence in its braidword.  That is, suppose $\hat{\alpha}$ has the coefficient sequence 
\[(a_1, \dots, a_{n-4},q,-1,1,-q;\delta^t).\]
Then let $\hat{\alpha}_0 = \hat{\alpha} \gamma$ so that 
\[\hat{\alpha}_0 \gamma \hat{\alpha}_0^{-1} = \hat{\alpha} \gamma \hat{\alpha}^{-1} = \sigma_1^0\sigma_2^N \alpha \gamma \alpha^{-1} \sigma_2^{-N}\sigma_1^0\]
 and $\hat{\alpha}_0$ has a braidword with coefficient sequence
 \[(a_1, \dots, a_{n-4},q,-1,1,-q,0,q,-2,-q,1;\delta^t).\]
This contracts to 
    \[(a_1, \dots, a_{n-4},q,-1,-1,-q,1;\delta^t)\]
    which rewrites to 
 \[(a_1, \dots, a_{n-4}-1;\delta^t).\]
Since $a_n <0$ and the original braidword for $\hat{\alpha}$ was alternating, we have $a_{n-4}<0$.  Hence $a_{n-4}-1<0$ and this is an alternating braidword of length $n-4$ for $\hat{\alpha}_0$.  However this contradicts Assumption ($\star$).

\end{proof}


\begin{table}[]
    \centering
\caption{$n+t$ is even.}
\label{tab:eventype}
   
    \tiny
    \begin{tabular}{@{}l *{15}{c}@{}}
    \multicolumn{10}{l}{\small $a_n<0$}\\
    \toprule
        & $\cdots$  & \ulpos{$a_{n-1}$}  & \ulneg{$a_{n}$} && \ulpos{$\,q\,$} & \ulneg{$-1$}  & \ulpos{$+1$} & \ulneg{$1-q$}  & \ulpos{$1-a_n$} & \ulneg{$-a_{n-1}$}  & $\cdots$ \\
    \bottomrule \\ \\ \\


    \multicolumn{10}{l}{\small$a_n >0$}\\
    \toprule
         & $\cdots$  & \ulneg{$a_{n-1}$}  & \ulpos{$a_{n}$}  & & \ulpos{$\,q\,$} & \ulneg{$-1$} & \ulpos{$+1$} & \ulneg{$1-q$} & \ulunk{$1-a_n$} & \ulpos{$-a_{n-1}$}  & $\cdots$ \\
          & $\cdots$   & \ulneg{$a_{n-1}$}  & \ulunk{$a_{n}-1$} & \ulneg{$-1$} & \ulpos{$q-1$} & \ulneg{$-1$} & \ulpos{$+1$} & \ulneg{$1-q$} & \ulunk{$1-a_n$} & \ulpos{$-a_{n-1}$} & $\cdots$ \\
    \midrule
         $a_{n}-1\geq 2$ & $\cdots$ & \ulneg{$a_{n-1}$}  & \ulpos{$a_{n}-1$} & \ulneg{$-1$} & \ulpos{$q-1$} & \ulneg{$-1$} & \ulpos{$+1$} & \ulneg{$2-q$} & \ulpos{$+1$} &\ulneg{$2-a_n$} & \ulpos{$-a_{n-1}$} & $\cdots$ \\
         $a_{n}-1=1$ & $\cdots$ & \ulneg{$a_{n-1}$}  & \ulpos{$+1$} & \ulneg{$-1$} & \ulpos{$q-1$} & \ulneg{$-1$} & \ulpos{$+1$} & \ulneg{$2-q$} && \ulpos{$1-a_{n-1}$} & $\cdots$ \\
         $a_{n}-1=0$ & $\cdots$ & \ulneg{$a_{n-1}-1$} && & \ulpos{$q-1$} & \ulneg{$-1$} & \ulpos{$+1$} &&& \ulunk{$1-q-a_{n-1}$} & $\cdots$ \\
    \bottomrule \\ \\
    \multicolumn{10}{l}{\small$a_{n-1}<0$ with $a_n =1$}\\
    \toprule
         & $\cdots$ & \ulpos{$a_{n-2}$}  & \ulneg{$a_{n-1}-1$}  && \ulpos{$q-1$} & \ulneg{$-1$} & \ulpos{$+1$} && \ulunk{$1-q-a_{n-1}$} & \ulneg{$-a_{n-2}$} & $\cdots$ \\
    \midrule
         $1-q-a_{n-1} \geq 2$ & $\cdots$ & \ulpos{$a_{n-2}$}  & \ulneg{$a_{n-1}-1$}  && \ulpos{$q-1$} & \ulneg{$-2$} &&& \ulpos{$-q-a_{n-1}$} & \ulneg{$-a_{n-2}$} & $\cdots$ \\
         $1-q-a_{n-1} = 1$ & $\cdots$ & \ulpos{$a_{n-2}$}  & \ulneg{$a_{n-1}-1$}  && \ulpos{$q-1$} &&&&& \ulneg{$-2-a_{n-2}$} & $\cdots$ \\
         $1-q-a_{n-1} = 0$ & $\cdots$ & \ulpos{$a_{n-2}$}  & \ulneg{$a_{n-1}-1$}  && \ulpos{$q-1$} & \ulneg{$-1$} &&&& \ulunk{$1-a_{n-2}$} & $\cdots$ \\
         $1-q-a_{n-1} = -1$ \\
         \phantom{X} with $a_{n-2}\geq 2$& $\cdots$ & \ulpos{$a_{n-2}$}  & \ulneg{$a_{n-1}-1$}  && \ulpos{$q-1$} & \ulneg{$-1$} & \ulpos{$+2$} &&& \ulneg{$1-a_{n-2}$} & \ulpos{$-a_{n-3}$} & $\cdots$ \\
         \phantom{X} with $a_{n-2}=1$&    $\cdots$ & \ulpos{$a_{n-2}$}  & \ulneg{$a_{n-1}-1$}  && \ulpos{$q-1$} & \ulneg{$-1$} &&&& \ulpos{$2-a_{n-3}$} & $\cdots$ \\
         $1-q-a_{n-1} \leq -2$\\
         \phantom{X} with $a_{n-2}\geq 2$& $\cdots$ & \ulpos{$a_{n-2}$}  & \ulneg{$a_{n-1}-1$}  && \ulpos{$q-1$} & \ulneg{$-1$} & \ulpos{$+1$} & \ulneg{$2-q-a_{n-1}$} & \ulpos{$+1$} & \ulneg{$1-a_{n-2}$} & \ulpos{$-a_{n-3}$} & $\cdots$ \\
         \phantom{X} with $a_{n-2}=1$& $\cdots$ & \ulpos{$a_{n-2}$}  & \ulneg{$a_{n-1}-1$}  && \ulpos{$q-1$} & \ulneg{$-1$} & \ulpos{$+1$} & \ulneg{$2-q-a_{n-1}$} && \ulpos{$1-a_{n-3}$} & $\cdots$\\                            
    \bottomrule \\ \\
    \multicolumn{10}{l}{\small$a_{n-2}>0$ with $(a_{n-1},a_n) =(1-q,1)$}\\
    \toprule
         &  $\cdots$ & \ulneg{$a_{n-3}$} & \ulpos{$a_{n-2}$}  & \ulneg{$-q$} & \ulpos{$q-1$} & \ulneg{$-1$} && \ulunk{$1-a_{n-2}$} & \ulpos{$-a_{n-3}$} & $\cdots$ \\
    \midrule
         $1-a_{n-2} \leq -2$ & $\cdots$ & \ulneg{$a_{n-3}$} & \ulpos{$a_{n-2}$}  & \ulneg{$-q$} & \ulpos{$\,q\,$} &&& \ulneg{$2-a_{n-2}$} & \ulpos{$-a_{n-3}$} & $\cdots$ \\
         $1-a_{n-2} = -1$ & $\cdots$ & \ulneg{$a_{n-3}$} & \ulpos{$a_{n-2}$}  & \ulneg{$-q$} &&&&& \ulpos{$q-a_{n-3}$} & $\cdots$ \\
         $1-a_{n-2} = 0$ & $\cdots$ & \ulneg{$a_{n-3}$} & \ulpos{$a_{n-2}$}  & \ulneg{$-q$} & \ulpos{$q-1$} &&&& \ulunk{$-1-a_{n-3}$} & $\cdots$ \\
    \bottomrule \\ \\
    \multicolumn{10}{l}{\small$a_{n-3}<0$ with $(a_{n-2}, a_{n-1}, a_{n}) = (1,1-q,1)$}\\
    \toprule
         & $\cdots$ & \ulpos{$a_{n-4}$}  & \ulneg{$a_{n-3}$} & \ulpos{$+1$} & \ulneg{$-q$} & \ulpos{$q-1$} &&& \ulunk{$-1-a_{n-3}$} & \ulneg{$-a_{n-4}$} & $\cdots$ \\
    \midrule
         $-1-a_{n-3} \geq 2$ & $\cdots$ & \ulpos{$a_{n-4}$}  & \ulneg{$a_{n-3}$} & \ulpos{$+1$} & \ulneg{$-q$} & \ulpos{$q-2$} & \ulneg{$-1$} && \ulpos{$-2-a_{n-3}$} & \ulneg{$-a_{n-4}$} & $\cdots$ \\
         $-1-a_{n-3} = 1$ & $\cdots$ & \ulpos{$a_{n-4}$}  & \ulneg{$a_{n-3}$} & \ulpos{$+1$} & \ulneg{$-q$} & \ulpos{$q-2$} &&& \ulneg{$-1-a_{n-4}$} & $\cdots$ \\
         $-1-a_{n-3} = 0$ & $\cdots$ & \ulpos{$a_{n-4}$}  & \ulneg{$a_{n-3}$} & \ulpos{$+1$} & \ulneg{$-q$} &&&& \ulunk{$q-1-a_{n-4}$} &  $\cdots$ \\
    \bottomrule \\ \\
    \multicolumn{10}{l}{\small$a_{n-4}>0$ with $(a_{n-3},a_{n-2}, a_{n-1}, a_{n}) = (-1,1,1-q,1)$}\\
    \toprule
        & $\cdots$ & \ulneg{$a_{n-5}$} & \ulpos{$a_{n-4}$}  & \ulneg{$-1$} & \ulpos{$+1$} & \ulneg{$-q$} &&& \ulunk{$q-1-a_{n-4}$} & \ulpos{$-a_{n-5}$}&  $\cdots$ \\
    \midrule
    $q-1-a_{n-4} \leq -2$ & $\cdots$ & \ulneg{$a_{n-5}$} & \ulpos{$a_{n-4}$}  & \ulneg{$-1$} & \ulpos{$+1$} & \ulneg{$1-q$} && \ulpos{$+1$} & \ulneg{$q-a_{n-4}$} & \ulpos{$-a_{n-5}$}&  $\cdots$ \\
    $q-1-a_{n-4} =-1 $ & $\cdots$ & \ulneg{$a_{n-5}$} & \ulpos{$a_{n-4}$}  & \ulneg{$-1$} & \ulpos{$+1$} & \ulneg{$1-q$} &&&& \ulpos{$1-a_{n-5}$}&  $\cdots$ \\
    $q-1-a_{n-4} =0$ & $\cdots$ & \ulneg{$a_{n-5}$} & \ulpos{$a_{n-4}$}  & \ulneg{$-1$} & \ulpos{$+1$} &  &&&  & \ulunk{$-q-a_{n-5}$}&  $\cdots$ \\
    $q-1-a_{n-4} =1$ \\
    \phantom{X} with $a_{n-5} \leq -2$ & $\cdots$ & \ulneg{$a_{n-5}$} & \ulpos{$a_{n-4}$}  & \ulneg{$-1$} & \ulpos{$+1$} & \ulneg{$-q-1$}  &&&  \ulpos{$-1-a_{n-5}$}& \ulneg{$-a_{n-6}$} & $\cdots$ \\
    \phantom{X} with $a_{n-5} = -1$ & $\cdots$ & \ulneg{$a_{n-5}$} & \ulpos{$a_{n-4}$}  & \ulneg{$-1$} & \ulpos{$+1$} & \ulneg{$-q$}  && & & \ulneg{$-q-1-a_{n-6}$} &  $\cdots$ \\
    $q-1-a_{n-4} \geq 2$ \\
    \phantom{X} with $a_{n-5} \leq -2$ & $\cdots$ & \ulneg{$a_{n-5}$} & \ulpos{$a_{n-4}$}  & \ulneg{$-1$} & \ulpos{$+1$} & \ulneg{$-q$} &&& \ulpos{$q-2-a_{n-4}$} & \ulneg{$-1$} & \ulpos{$-1-a_{n-5}$}&  $\cdots$ \\
     \phantom{X} with $a_{n-5} = -1$ & $\cdots$ & \ulneg{$a_{n-5}$} & \ulpos{$a_{n-4}$}  & \ulneg{$-1$} & \ulpos{$+1$} & \ulneg{$-q$} &&& \ulpos{$q-2-a_{n-4}$} & & \ulneg{$1-a_{n-6}$} &  $\cdots$ \\
    \bottomrule \\ \\
    \multicolumn{10}{l}{\small$a_{n-5}<0$ with $(a_{n-4},a_{n-3},a_{n-2}, a_{n-1}, a_{n}) = (q-1,-1,1,1-q,1)$}\\
    \toprule
     & $\cdots$ & \ulpos{$a_{n-6}$} & \ulneg{$a_{n-5}$} & \ulpos{$q-1$}  & \ulneg{$-1$} & \ulpos{$+1$} &  &  & \ulunk{$-q-a_{n-5}$}&  \ulneg{$-a_{n-6}$} & $\cdots$ \\
    \midrule
    $-q-a_{n-5} \geq 2$ & $\cdots$ & \ulpos{$a_{n-6}$} & \ulneg{$a_{n-5}$} & \ulpos{$q-1$}  & \ulneg{$-2$} & &  &  & \ulpos{$-1-q-a_{n-5}$}&  \ulneg{$-a_{n-6}$} & $\cdots$ \\
    $-q-a_{n-5} =1$ & $\cdots$ & \ulpos{$a_{n-6}$} & \ulneg{$a_{n-5}$} & \ulpos{$q-1$}  &  &  &  &  &  &  \ulneg{$-2-a_{n-6}$} & $\cdots$ \\
    $-q-a_{n-5} =0$ & $\cdots$ & \ulpos{$a_{n-6}$} & \ulneg{$a_{n-5}$} & \ulpos{$q-1$}  & \ulneg{$-1$} &  &  &  & &  \ulunk{$1-a_{n-6}$} & $\cdots$ \\
    $-q-a_{n-5} =-1$ \\ 
    \phantom{X} with $a_{n-6} \leq -2$ & $\cdots$ & \ulpos{$a_{n-6}$} & \ulneg{$a_{n-5}$} & \ulpos{$q-1$}  & \ulneg{$-1$} & \ulpos{$+2$} &  &  & &  \ulneg{$1-a_{n-6}$} &\ulpos{$-a_{n-7}$}& $\cdots$ \\
    \phantom{X} with $a_{n-6} = -1$ & $\cdots$ & \ulpos{$a_{n-6}$} & \ulneg{$a_{n-5}$} & \ulpos{$q-1$}  & \ulneg{$-1$} & &  &  & &  \ulpos{$2-a_{n-7}$} & $\cdots$ \\
    $-q-a_{n-5} \leq -2$ \\
    \phantom{X} with $a_{n-6} \leq -2$ & $\cdots$ & \ulpos{$a_{n-6}$} & \ulneg{$a_{n-5}$} & \ulpos{$q-1$}  & \ulneg{$-1$} & \ulpos{$+1$} &    & \ulneg{$1-q-a_{n-5}$}& \ulpos{$+1$} & \ulneg{$1-a_{n-6}$} &\ulpos{$-a_{n-7}$}& $\cdots$ \\
    \phantom{X} with $a_{n-6} = -1$ & $\cdots$ & \ulpos{$a_{n-6}$} & \ulneg{$a_{n-5}$} & \ulpos{$q-1$}  & \ulneg{$-1$} & \ulpos{$+1$} &    & \ulneg{$1-q-a_{n-5}$}& &\ulpos{$+1-a_{n-7}$}  & $\cdots$ \\
    \bottomrule \\ 
    \end{tabular}
\end{table}

\begin{table}[]
    \centering
    \caption{$n+t$ is odd}
    \label{tab:oddtype}
    \tiny
    \begin{tabular}{@{}ll *{13}{c}@{}}
        \multicolumn{10}{l}{\small$a_{n}>0$}\\
    \toprule
         &   $\dots$ & \ulneg{$a_{n-1}$}  && \ulpos{$a_n + q$} & \ulneg{$-1$} & \ulpos{$+1$} & \ulneg{$1-q$} & \ulpos{$+1$} & \ulneg{$-a_n$} &  \ulpos{$-a_{n-1}$} & $\dots$ \\
    \bottomrule \\ \\
        \multicolumn{10}{l}{\small$a_{n}<0$}\\
    \toprule
     &   $\dots$    & \ulpos{$a_{n-1}$} && \ulunk{$a_n + q$} &  \ulneg{$-1$} & \ulpos{$+1$} & \ulneg{$1-q$} & \ulpos{$+1$} & \ulpos{$-a_n$} & \ulneg{$-a_{n-1}$} &  $\dots$ \\
     &  $\dots$    & \ulpos{$a_{n-1}$} && \ulunk{$a_n+1 + q$} && \ulpos{$+2$} & \ulneg{$-q$} & & \ulunk{$-1-a_n$} & \ulneg{$-a_{n-1}$} &  $\dots$ \\
    \midrule
    $a_n+1+q = q$  &   $\dots$   & \ulpos{$a_{n-1}-1$} & \ulneg{$-1$}  & \ulpos{$q-2$} & \ulneg{$-1$} & \ulpos{$+1$} && \ulneg{$-q-a_{n-1}$}  &  $\dots$ \\
    $3 \leq a_n+1+q \leq q-1$\\
    \phantom{X} with $a_{n-1}\geq 2$ & $\dots$  & \ulpos{$a_{n-1}-1$} & \ulneg{$-1$} &\ulpos{$a_n -1 + q$} & \ulneg{$-1$} & \ulpos{$+2$} & \ulneg{$-q$} &  \ulpos{$-1-a_n$} & \ulneg{$-a_{n-1}$}  &  $\dots$ \\
    \phantom{X} with $a_{n-1}=1$ &   $\dots$  & \ulneg{$a_{n-2}-1$} &&\ulpos{$a_n -1 + q$} & \ulneg{$-1$} & \ulpos{$+2$} & \ulneg{$-q$} &  \ulpos{$-1-a_n$} & \ulneg{$-a_{n-1}$} & \ulpos{$-a_{n-2}$} &  $\dots$ \\
    $a_n+1+q = 2$ \\
    \phantom{X} with $a_{n-1}\geq 2$ &   $\dots$   & \ulpos{$a_{n-1}-1$} & && \ulneg{$-2$} &\ulpos{$+1$} & \ulneg{$-q$} & \ulpos{$q-2$} & \ulneg{$-a_{n-1}$} & \ulpos{$-a_{n-2}$} & $\dots$ \\
    \phantom{X} with $a_{n-1}=1$ & $\dots$ & \ulneg{$a_{n-2}-2$} &&&&\ulpos{$+1$} & \ulneg{$-q$} & & \ulpos{$q-2$} & \ulneg{$-a_{n-1}$} &  $\dots$ \\
    $a_n+1+q = 1$ &   $\dots$    & \ulunk{$a_{n-1}-2$} &  &  &&& \ulneg{$-1-q$} & & \ulpos{$q-1$} & \ulneg{$-a_{n-1}$} &  $\dots$ \\
    $a_n+1+q = 0$ &   $\dots$  & \ulpos{$a_{n-1}+2$} &   &   &&& \ulneg{$-q$} &&  \ulpos{$q$} & \ulneg{$-a_{n-1}$}  &  $\dots$ \\
    $a_n+1+q \leq -1$ &   $\dots$    & \ulpos{$a_{n-1}$} & & \ulneg{$a_n+1 + q$} && \ulpos{$+2$} & \ulneg{$-q$} && \ulpos{$-1-a_n$} & \ulneg{$-a_{n-1}$} &   $\dots$ \\
    \bottomrule \\ \\
    \multicolumn{10}{l}{\small$a_{n-1}>0$ with $a_n=-q$}\\
    \toprule
    &   $\dots$  & \ulneg{$a_{n-2}$}  & \ulunk{$a_{n-1}-2$} & \ulneg{$-1-q$} &  \ulpos{$q-1$} & \ulneg{$-a_{n-1}$} & \ulpos{$-a_{n-2}$} &  $\dots$ \\
    \midrule
        $a_{n-1}-2\geq 1$ &   $\dots$  & \ulneg{$a_{n-2}$}  & \ulpos{$a_{n-1}-2$} & \ulneg{$-1-q$} &  \ulpos{$q-1$} & \ulneg{$-a_{n-1}$} & \ulpos{$-a_{n-2}$} &  $\dots$ \\
        $a_{n-1}-2=0$ &   $\dots$  & \ulneg{$a_{n-2}-1-q$} &&&  \ulpos{$q-1$} & \ulneg{$-a_{n-1}$} & \ulpos{$-a_{n-2}$} &  $\dots$ \\
        $a_{n-1}-2=-1$ &   $\dots$  & \ulunk{$a_{n-2}+1$} && \ulneg{$-q$} &  \ulpos{$q-1$} & \ulneg{$-a_{n-1}$} & \ulpos{$-a_{n-2}$} &   $\dots$ \\

  \bottomrule \\ \\
    \multicolumn{10}{l}{\small$a_{n-2}<0$ with $(a_{n-1},a_{n})=(1,-q)$}\\
    \toprule
         &   $\dots$  & \ulpos{$a_{n-3}$}& \ulunk{$a_{n-2}+1$} && \ulneg{$-q$} &  \ulpos{$q-1$} & \ulneg{$-1$} & \ulpos{$-a_{n-2}$} & \ulneg{$-a_{n-3}$} &  $\dots$ \\
    \midrule
        $a_{n-2}+1\leq-2$ &   $\dots$  & \ulpos{$a_{n-3}$}& \ulneg{$a_{n-2}+2$} & \ulpos{$+1$}& \ulneg{$1-q$} &  \ulpos{$q-1$} & \ulneg{$-1$} & \ulpos{$-a_{n-2}$} & \ulneg{$-a_{n-3}$} &  $\dots$ \\
        $a_{n-2}+1=-1$ &   $\dots$  & \ulpos{$a_{n-3}+1$}&&&  \ulneg{$1-q$} &  \ulpos{$q-1$} & \ulneg{$-1$} & \ulpos{$-a_{n-2}$} & \ulneg{$-a_{n-3}$} &  $\dots$ \\
        $a_{n-2}+1=0$ &   $\dots$  & \ulunk{$a_{n-3}-q$}&&&&  \ulpos{$q-1$} & \ulneg{$-1$} & \ulpos{$-a_{n-2}$} & \ulneg{$-a_{n-3}$} &  $\dots$ \\
     \bottomrule \\ \\
    \multicolumn{10}{l}{\small$a_{n-3}>0$ with $(a_{n-2},a_{n-1},a_{n})=(-1,1,-q)$}\\
    \toprule
        $a_{n-3}>0$ &   $\dots$   & \ulneg{$a_{n-4}$} & \ulunk{$a_{n-3}-q$}&&  \ulpos{$q-1$} & \ulneg{$-1$} & \ulpos{$+1$} & \ulneg{$-a_{n-3}$} & \ulpos{$-a_{n-4}$}  & $\dots$ \\
    \midrule
        $a_{n-3}-q\leq -1$ \\
        \phantom{X} with $a_{n-4}\leq -2$ &   $\dots$   & \ulneg{$a_{n-4}+1$} & &  &\ulpos{$q$} & \ulneg{$-1$} & \ulpos{$+1$} & \ulneg{$-a_{n-3}$} & \ulpos{$-a_{n-4}$} &  $\dots$ \\
        \phantom{X} with $a_{n-4}= -1$ &   $\dots$  & \ulpos{$a_{n-5}+q$} &&&& \ulneg{$-1$} & \ulpos{$+1$} & \ulneg{$-a_{n-3}$} & \ulpos{$-a_{n-4}$} &  $\dots$ \\
        $a_{n-3}-q=0$ &   $\dots$   & \ulunk{$a_{n-4}+q-1$} &&&& \ulneg{$-1$} & \ulpos{$+1$} & \ulneg{$-a_{n-3}$} & \ulpos{$-a_{n-4}$}  & $\dots$ \\
        $a_{n-3}-q=1$ &   $\dots$   & \ulneg{$a_{n-4}-1$} &&&  \ulpos{$q-2$} & \ulneg{$-1$} & \ulpos{$+1$} & \ulneg{$-a_{n-3}$} & \ulpos{$-a_{n-4}$}  & $\dots$ \\
        $a_{n-3}-q\geq 2$ &   $\dots$   & \ulneg{$a_{n-4}$} & \ulpos{$a_{n-3}-q-1$}& \ulneg{$-1$} &  \ulpos{$q-2$} & \ulneg{$-1$} & \ulpos{$+1$} & \ulneg{$-a_{n-3}$} & \ulpos{$-a_{n-4}$}  & $\dots$ \\
     \bottomrule \\ \\
    \multicolumn{10}{l}{\small$a_{n-4}<0$ with $(a_{n-3},a_{n-2},a_{n-1},a_{n})=(q,-1,1,-q)$}\\
    \toprule
        $a_{n-4}<0$ &   $\dots$  & \ulpos{$a_{n-5}$} & \ulunk{$a_{n-4}+q-1$} & \ulneg{$-1$} & \ulpos{$+1$} & \ulneg{$-q$} & \ulpos{$-a_{n-4}$} & \ulneg{$-a_{n-5}$} & $\dots$ \\
         &   $\dots$  & \ulpos{$a_{n-5}$} & \ulunk{$a_{n-4}+q$} &  & \ulpos{$+2$} & \ulneg{$-q$} & \ulpos{$-a_{n-4}$} & \ulneg{$-a_{n-5}$} & $\dots$ \\
    \midrule
    $3 \leq a_{n-4}+q \leq q-1$ \\
    \phantom{X} with $a_{n-5}\geq 2$ & $\dots$    & \ulpos{$a_{n-5}-1$} & \ulneg{$-1$} &\ulpos{$a_{n-4} -1 + q$} & \ulneg{$-1$} & \ulpos{$+2$} & \ulneg{$-q$} &  \ulpos{$-a_{n-4}$} & \ulneg{$-a_{n-5}$} &  $\dots$ \\
    \phantom{X} with $a_{n-5}=1$ &   $\dots$  & \ulneg{$a_{n-6}-1$} &&\ulpos{$a_{n-4} -1 + q$} & \ulneg{$-1$} & \ulpos{$+2$} & \ulneg{$-q$} &  \ulpos{$-a_{n-4}$} & \ulneg{$-a_{n-5}$} &   $\dots$ \\
    $a_{n-4}+q = 2$ \\
    \phantom{X} with $a_{n-5}\geq 2$ &   $\dots$   & \ulpos{$a_{n-5}-1$} && &\ulneg{$-2$} &\ulpos{$+1$} & \ulneg{$-q$} &  \ulpos{$q-2$} & \ulneg{$-a_{n-5}$} &  $\dots$ \\
    \phantom{X} with $a_{n-5}=1$ & $\dots$ & \ulneg{$a_{n-6}-2$} &&&&\ulpos{$+1$} & \ulneg{$-q$} &  \ulpos{$q-2$} & \ulneg{$-a_{n-5}$} &  $\dots$ \\
    $a_{n-4}+q = 1$ &   $\dots$    & \ulunk{$a_{n-5}-2$} &  & & && \ulneg{$-1-q$} &  \ulpos{$q-1$} & \ulneg{$-a_{n-5}$}  &  $\dots$ \\
    $a_{n-4}+q = 0$ &   $\dots$    & \ulpos{$a_{n-5}+2$} &   &   &&& \ulneg{$-q$} &  \ulpos{$q$} & \ulneg{$-a_{n-5}$} &   $\dots$ \\
    $a_{n-4}+q \leq -1$ &   $\dots$    & \ulpos{$a_{n-5}$} && \ulneg{$a_{n-4}+1 + q$} && \ulpos{$+2$} & \ulneg{$-q$} & \ulpos{$-a_{n-4}$} & \ulneg{$-a_{n-5}$} &   $\dots$ \\
    \bottomrule \\ 
    \end{tabular}
    \end{table}


\begin{table}[]
    \centering
\caption{$n+t$ is even, terminal conditions}
\label{tab:eventypeterminal}
   
    \tiny
    \begin{tabular}{@{}l *{15}{c}@{}}
    \multicolumn{10}{l}{\small $n=1$ with $a_1=a_n<0$}\\
    \toprule
        &   &   & \ulneg{$a_{n}$} && \ulpos{$\,q\,$} & \ulneg{$-1$}  & \ulpos{$+1$} & \ulneg{$1-q$}  & \ulpos{$1-a_n$} &   &  \\
    \bottomrule \\ \\ \\


    \multicolumn{10}{l}{\small $n=1$ with $a_1=a_n >0$}\\
    \toprule
         &   &   & \ulpos{$a_{n}$}  & & \ulpos{$\,q\,$} & \ulneg{$-1$} & \ulpos{$+1$} & \ulneg{$1-q$} & \ulunk{$1-a_n$} &   &  \\
          &   &   & \ulunk{$a_{n}-1$} & \ulneg{$-1$} & \ulpos{$q-1$} & \ulneg{$-1$} & \ulpos{$+1$} & \ulneg{$1-q$} & \ulunk{$1-a_n$} &   &  \\
    \midrule
         $a_{n}-1\geq 2$ &  &   & \ulpos{$a_{n}-1$} & \ulneg{$-1$} & \ulpos{$q-1$} & \ulneg{$-1$} & \ulpos{$+1$} & \ulneg{$2-q$} & \ulpos{$+1$} &\ulneg{$2-a_n$} &  &  \\
         $a_{n}-1=1$ &  &   & \ulpos{$+1$} & \ulneg{$-1$} & \ulpos{$q-1$} & \ulneg{$-1$} & \ulpos{$+1$} & \ulneg{$2-q$} &&  &  \\
         $a_{n}-1=0$ &  &  && & \ulpos{$q-1$} & \ulneg{$-1$} & \ulpos{$+1$} &&&  & \\
    \bottomrule \\ \\
    \multicolumn{10}{l}{\small $n=2$ with $a_1=a_{n-1}<-1$ and $a_2=a_n =1$}\\
    \toprule
         &  &   & \ulneg{$a_{n-1}-1$}  && \ulpos{$q-1$} & \ulneg{$-1$} & \ulpos{$+1$} && \ulunk{$1-q-a_{n-1}$} &  &  \\
    \midrule
         $1-q-a_{n-1} \geq 2$ &  &   & \ulneg{$a_{n-1}-1$}  && \ulpos{$q-1$} & \ulneg{$-2$} &&& \ulpos{$-q-a_{n-1}$} &  &  \\
         $1-q-a_{n-1} = 1$ &  &   & \ulneg{$a_{n-1}-1$}  && \ulpos{$q-1$} &&&&&  &  \\
         $1-q-a_{n-1} = 0$ &  &   & \ulneg{$a_{n-1}-1$}  && \ulpos{$q-1$} & \ulneg{$-1$} &&&&  &  \\
         $1-q-a_{n-1} \leq -1$ &  &   & \ulneg{$a_{n-1}-1$}  && \ulpos{$q-1$} & \ulneg{$-1$} & \ulpos{$+1$} && \ulneg{$1-q-a_{n-1}$} &  &  \\

    \bottomrule \\ \\
    \multicolumn{10}{l}{\small $n=3$ with $a_1=a_{n-2}>0$ and $(a_2,a_3)=(a_{n-1},a_n) =(1-q,1)$}\\
    \toprule
         & &  & \ulpos{$a_{n-2}$}  & \ulneg{$-q$} & \ulpos{$q-1$} & \ulneg{$-1$} && \ulunk{$1-a_{n-2}$} &  &  \\
    \midrule
         $1-a_{n-2} \leq -2$ &  &  & \ulpos{$a_{n-2}$}  & \ulneg{$-q$} & \ulpos{$\,q\,$} &&& \ulneg{$2-a_{n-2}$} & &  \\
         $1-a_{n-2} = -1$ & &  & \ulpos{$a_{n-2}$}  & \ulneg{$-q$} &&&&&  &  \\
         $1-a_{n-2} = 0$ &  &  & \ulpos{$a_{n-2}$}  & \ulneg{$-q$} & \ulpos{$q-1$} &&&&  &  \\
    \bottomrule \\ \\
    \multicolumn{10}{l}{\small $n=4$ with $a_1=a_{n-3}<0$ and $(a_2,a_3,a_4)=(a_{n-2}, a_{n-1}, a_{n}) = (1,1-q,1)$}\\
    \toprule
         &  & & \ulneg{$a_{n-3}$} & \ulpos{$+1$} & \ulneg{$-q$} & \ulpos{$q-1$} &&& \ulunk{$-1-a_{n-3}$} & & \\
    \midrule
         $-1-a_{n-3} \geq 2$ & &  & \ulneg{$a_{n-3}$} & \ulpos{$+1$} & \ulneg{$-q$} & \ulpos{$q-2$} & \ulneg{$-1$} && \ulpos{$-2-a_{n-3}$} & & \\
         $-1-a_{n-3} = 1$ & &  & \ulneg{$a_{n-3}$} & \ulpos{$+1$} & \ulneg{$-q$} & \ulpos{$q-2$} &&& & \\
         $-1-a_{n-3} = 0$ & &  & \ulneg{$a_{n-3}$} & \ulpos{$+1$} & \ulneg{$-q$} &&&& & \\
    \bottomrule \\ \\
    \multicolumn{10}{l}{\small$a_{n-4}>0$ with $(a_{n-3},a_{n-2}, a_{n-1}, a_{n}) = (-1,1,1-q,1)$, no $a_{n-5}$}\\
    \toprule
        & & & \ulpos{$a_{n-4}$}  & \ulneg{$-1$} & \ulpos{$+1$} & \ulneg{$-q$} &&& \ulunk{$q-1-a_{n-4}$} & \\
    \midrule
    $q-1-a_{n-4} \leq -2$ & & & \ulpos{$a_{n-4}$}  & \ulneg{$-1$} & \ulpos{$+1$} & \ulneg{$1-q$} && \ulpos{$+1$} & \ulneg{$q-a_{n-4}$} & & \\
    $q-1-a_{n-4} =-1 $ & & & \ulpos{$a_{n-4}$}  & \ulneg{$-1$} & \ulpos{$+1$} & \ulneg{$1-q$} &&&& & \\
    $q-1-a_{n-4} =0$ & & & \ulpos{$a_{n-4}$}  & \ulneg{$-1$} & \ulpos{$+1$} &  &&&  & & \\
    $q-1-a_{n-4} \geq 1$ & & & \ulpos{$a_{n-4}$}  & \ulneg{$-1$} & \ulpos{$+1$} & \ulneg{$-q$} &&& \ulpos{$q-1-a_{n-4}$} & \\
    
    \bottomrule \\ \\
    \multicolumn{10}{l}{\small$a_{n-5}<0$ with $(a_{n-4},a_{n-3},a_{n-2}, a_{n-1}, a_{n}) = (q-1,-1,1,1-q,1)$, no $a_{n-6}$}\\
    \toprule
     & & & \ulneg{$a_{n-5}$} & \ulpos{$q-1$}  & \ulneg{$-1$} & \ulpos{$+1$} &  &  & \ulunk{$-q-a_{n-5}$}&  & \\
    \midrule
    $-q-a_{n-5} \geq 2$ & & & \ulneg{$a_{n-5}$} & \ulpos{$q-1$}  & \ulneg{$-2$} & &  &  & \ulpos{$-1-q-a_{n-5}$}&  & \\
    $-q-a_{n-5} =1$ & & & \ulneg{$a_{n-5}$} & \ulpos{$q-1$}  &  &  &  &  &  &  & \\
    $-q-a_{n-5} =0$ & & & \ulneg{$a_{n-5}$} & \ulpos{$q-1$}  & \ulneg{$-1$} &  &  &  & &  &\\
    $-q-a_{n-5} \leq -1$ & & & \ulneg{$a_{n-5}$} & \ulpos{$q-1$}  & \ulneg{$-1$} & \ulpos{$+1$} &  &  & \ulneg{$-q-a_{n-5}$}&  & \\
    \bottomrule \\ \\
    \multicolumn{10}{l}{\small$a_{n-6}>0$ with $(a_{n-5},a_{n-4},a_{n-3},a_{n-2}, a_{n-1}, a_{n}) = (-q, q-1,-1,1,1-q,1)$, no $a_{n-7}$}\\
    \toprule
     & && \ulpos{$a_{n-6}$} & \ulneg{$-q$} & \ulpos{$q-1$}  & \ulneg{$-1$} &  &   \ulunk{$1-a_{n-6}$} & \\
    \bottomrule \\
    \end{tabular}
\end{table}

\begin{table}[]
    \centering
    \caption{$n+t$ is odd, terminal conditions}
    \label{tab:oddtypeterminal}
    \tiny
    \begin{tabular}{@{}ll *{13}{c}@{}}
        \multicolumn{10}{l}{\small $a_{n}>0$, no $a_{n-1}$}\\
    \toprule
         &     && \ulpos{$a_n + q$} & \ulneg{$-1$} & \ulpos{$+1$} & \ulneg{$1-q$} & \ulpos{$+1$} & \ulneg{$-a_n$} &  & \\
    \bottomrule \\ \\
        \multicolumn{10}{l}{\small$a_{n}<0$, no $a_{n-1}$}\\
    \toprule
     &   && \ulunk{$a_n + q$} &  \ulneg{$-1$} & \ulpos{$+1$} & \ulneg{$1-q$} & \ulpos{$+1$} & \ulpos{$-a_n$} &  \\
     &   && \ulunk{$a_n+1 + q$} && \ulpos{$+2$} & \ulneg{$-q$} & & \ulunk{$-1-a_n$} & & \\
    \midrule
    $a_n+1+q = q$     & &   & \ulpos{$q-1$} & \ulneg{$-1$} & \ulpos{$+1$} &   &   \\
    $2\leq a_n+1+q \leq q-1$ && & \ulpos{$a_n+q$} & \ulneg{-1} & \ulpos{$+1$} & \ulneg{$-q$} && \ulpos{$-1-a_n$} \\
    $a_n+1+q = 1 $ && & &&& \ulneg{$-1-q$} && \ulpos{$-1+q$}\\
    $a_n+1+q = 0 $ && & &&& \ulneg{$-q$} && \ulpos{$q$} \\
    $a_n+1+q \leq -1 $& && \ulneg{$a_n+1 + q$} && \ulpos{$+2$} & \ulneg{$-q$} & & \ulpos{$-1-a_n$} \\
    \bottomrule \\ \\
    \multicolumn{10}{l}{\small$a_{n-1}>0$ with $a_n=-q$, no $a_{n-2}$}\\
    \toprule
    &   &  & \ulunk{$a_{n-1}-2$} & \ulneg{$-1-q$} &  \ulpos{$q-1$} & \ulneg{$-a_{n-1}$} & &\\
    \midrule
        $a_{n-1}-2\geq 1$ &   & & \ulpos{$a_{n-1}-2$} & \ulneg{$-1-q$} &  \ulpos{$q-1$} & \ulneg{$-a_{n-1}$} & & \\
        $a_{n-1}-2=0$ &   & &&&  \ulpos{$q-1$} & \ulneg{$-a_{n-1}$} & & \\
        $a_{n-1}-2=-1$ &   & && \ulneg{$-q$} &  \ulpos{$q-1$} & \ulneg{$-a_{n-1}$} & & \\

  \bottomrule \\ \\
    \multicolumn{10}{l}{\small$a_{n-2}<0$ with $(a_{n-1},a_{n})=(1,-q)$, no $a_{n-3}$}\\
    \toprule
         &   && \ulunk{$a_{n-2}+1$} && \ulneg{$-q$} &  \ulpos{$q-1$} & \ulneg{$-1$} & \ulpos{$-a_{n-2}$} & & \\
    \midrule
        $a_{n-2}+1\leq-2$ &   && \ulneg{$a_{n-2}+2$} & \ulpos{$+1$}& \ulneg{$1-q$} &  \ulpos{$q-1$} & \ulneg{$-1$} & \ulpos{$-a_{n-2}$} & & \\
        $a_{n-2}+1=-1$ &   & &&&  \ulneg{$1-q$} &  \ulpos{$q-1$} & \ulneg{$-1$} & \ulpos{$-a_{n-2}$} & & \\
        $a_{n-2}+1=0$ &   & &&&&  \ulpos{$q-1$} & \ulneg{$-1$} & \ulpos{$-a_{n-2}$} & & \\
     \bottomrule \\ \\
    \multicolumn{10}{l}{\small$a_{n-3}>0$ with $(a_{n-2},a_{n-1},a_{n})=(-1,1,-q)$, no $a_{n-4}$}\\
    \toprule
         & &   & \ulunk{$a_{n-3}-q$}&&  \ulpos{$q-1$} & \ulneg{$-1$} & \ulpos{$+1$} & \ulneg{$-a_{n-3}$} &  \\
    \midrule
        $a_{n-3}-q\leq -1$ &   & & \ulneg{$a_{n-3}-q$}&&  \ulpos{$q-1$} & \ulneg{$-1$} & \ulpos{$+1$} & \ulneg{$-a_{n-3}$} &  \\
        $a_{n-3}-q=0$ &   & &&&& \ulneg{$-1$} & \ulpos{$+1$} & \ulneg{$-a_{n-3}$} & & \\
        $a_{n-3}-q=1$ &   & &&&  \ulpos{$q-2$} & \ulneg{$-1$} & \ulpos{$+1$} & \ulneg{$-a_{n-3}$} & & \\
        $a_{n-3}-q\geq 2$ &   & & \ulpos{$a_{n-3}-q-1$}& \ulneg{$-1$} &  \ulpos{$q-2$} & \ulneg{$-1$} & \ulpos{$+1$} & \ulneg{$-a_{n-3}$} & & \\
     \bottomrule \\ \\
    \multicolumn{10}{l}{\small$a_{n-4}<0$ with $(a_{n-3},a_{n-2},a_{n-1},a_{n})=(q,-1,1,-q)$, no $a_{n-5}$}\\
    \toprule
         &   & & \ulunk{$a_{n-4}+q-1$} & \ulneg{$-1$} & \ulpos{$+1$} & \ulneg{$-q$} & \ulpos{$-a_{n-4}$} & & \\
         &  &  & \ulunk{$a_{n-4}+q$} &  & \ulpos{$+2$} & \ulneg{$-q$} & \ulpos{$-a_{n-4}$} & & \\
    \midrule
    $3 \leq a_{n-4}+q \leq q-1$ &   & & \ulpos{$a_{n-4}+q-1$} & \ulneg{$-1$} & \ulpos{$+1$} & \ulneg{$-q$} & \ulpos{$-a_{n-4}$} & &\\
    %
    $a_{n-4}+q = 2$ &   & &  & \ulneg{$-2$} & \ulpos{$+1$} & \ulneg{$-q$} & \ulpos{$-a_{n-4}$} & &\\
    %
    %
    $a_{n-4}+q = 1$ &  & &   & && \ulneg{$-1-q$} &  \ulpos{$q-1$} & & \\
    $a_{n-4}+q = 0$ &   & &      &&& \ulneg{$-q$} &  \ulpos{$q$} & & \\
    $a_{n-4}+q \leq -1$ &    && \ulneg{$a_{n-4}+1 + q$} && \ulpos{$+2$} & \ulneg{$-q$} & \ulpos{$-a_{n-4}$} & & \\
    \bottomrule \\ \\
    \multicolumn{10}{l}{\small$a_{n-5}>0$ with $(a_{n-4},a_{n-3},a_{n-2},a_{n-1},a_{n})=(1-q,q,-1,1,-q)$, no $a_{n-6}$}\\
    \toprule
    &   &  & \ulunk{$a_{n-5}-2$}   & \ulneg{$-1-q$} &  \ulpos{$q-1$} & \ulneg{$-a_{n-5}$} &  \\
    \bottomrule
    \end{tabular}
    \end{table}

\clearpage

\bibliographystyle{alpha}
\bibliography{references}

\end{document}